\documentclass[11pt]{amsart}

\usepackage{amsfonts}
\usepackage{amsmath}
\usepackage{amssymb}
\usepackage{amsthm}
\usepackage{calc}
\usepackage{stmaryrd}
\usepackage{mathtools}
\usepackage{graphicx}
\usepackage{url}
\usepackage{multicol}
\usepackage{enumitem}
\usepackage{xspace}
\usepackage{color}
\usepackage{cancel}
\usepackage{tikz}
\usetikzlibrary{arrows,backgrounds,positioning,fit,calc}
\usetikzlibrary{shapes,patterns}
\usepackage[colorlinks=true, linkcolor=blue, citecolor=blue, urlcolor=blue]{hyperref}

\theoremstyle{plain}
\newtheorem{theorem}{Theorem}[section]
\newtheorem{lemma}[theorem]{Lemma}
\newtheorem{proposition}[theorem]{Proposition}
\newtheorem{corollary}[theorem]{Corollary}
\theoremstyle{definition}
\newtheorem{definition}[theorem]{Definition}
\newtheorem{example}[theorem]{Example}
\newtheorem{remark}[theorem]{Remark}

\numberwithin{equation}{section}

\newcommand{\forclassf}{\mathcal{F}}

\newcommand{\Paths}{\mathsf{Paths}}
\newcommand{\Stems}{\mathsf{Stems}}

\newcommand{\ndv}{v}
\newcommand{\ndw}{w}

\newcommand{\bridge}[2][1pt]{
	\newdimen\height
	\newdimen\width
	\setbox0=\hbox{$#2$}
	\height=\ht0
	\width=\wd0
	\hspace{1pt}
	\overbracket[0.5pt][1pt]{\hspace{#1} \smash{#2} \rule[0.9\height]{0pt}{0pt} \hspace{#1*3/2}}
	\hspace{1pt}
}

\newcommand{\bridget}{\bridge{\ndt}}
\newcommand{\bridgeu}{\bridge{\ndu}}
\newcommand{\bridgev}{\bridge{\ndv}}

\newcommand{\bridgeT}{\bridge{T}}
\newcommand{\bridgetree}{\bridge{\tree}}

\newcommand{\fprod}[1][f]{\times_{\!#1}}

\newcommand{\term}[1]{\textup{\textbf{#1}}}
\newcommand{\terminology}[1]{\term{#1}}

\newcommand{\sidebyside}[2]{
    \hbox to \textwidth{
                                            \vtop{\hsize=.45 \textwidth \parindent=0pt \centering #1 \vskip1sp}
                                            \hfill
                                            \vtop{\hsize=.45 \textwidth \parindent=0pt \centering #2}
                                            } }

\newcommand{\cut}[1]{}
\newcommand{\vcut}[1]{}

\newcommand{\vnote}[1]{{\ \color{purple}\bf{}{\small VG: #1}}}

\newcommand{\defstyle}[1]{\textup{\textbf{#1}}}

\newcommand{\cmp}[1]{\textnormal{\textsf{(C#1)}}} 

\newcommand{\tree}{\ensuremath{\mathfrak{T}}}
\newcommand{\trt}{\mathfrak{T}}

\newcommand{\forestf}{\mathfrak{F}}
\newcommand{\forestg}{\mathfrak{G}}

\newcommand{\treet}{(T; <)}

\newcommand{\trscl}{\mathcal{S}}

\newcommand{\ndr}{r}
\newcommand{\nds}{s}
\newcommand{\ndt}{t}
\newcommand{\ndu}{u}

\newcommand{\tl}[2]{{#1}^{< #2}}
\newcommand{\tleq}[2]{{#1}^{\leqslant #2}}
\newcommand{\tg}[2]{{#1}^{> #2}}
\newcommand{\tgeq}[2]{{#1}^{\geqslant #2}}

\newcommand{\pathp}{\mathsf{P}}
\newcommand{\patha}{\mathsf{A}}
\newcommand{\pathb}{\mathsf{B}}

\newcommand{\pathq}{\mathsf{Q}}

\newcommand{\stem}{\mathsf{S}}
\newcommand{\stemr}{\mathsf{R}}

\newcommand{\graft}{\mathsf{Gr}} 
\newcommand{\tgraft}{\mathit{Gr}} 
\newcommand{\gprod}{\times_{\mathsf{gr}}}

\newcommand{\T}{\texttt{T}}

\renewcommand{\epsilon}{\varepsilon}

\newcommand{\N}{\mathbb{N}}

\newcommand{\dom}{\domain}

\newcommand{\domain}[1]{{\rm dom}(#1)}

\newcommand{\addsymbol}[1]{}

\renewcommand{\forestf}{\mathfrak{F}}
\newcommand{\rest}{\!\!\restriction}

\newcommand{\pathpro}{\mathcal{P}}

\renewcommand{\bridge}[2][1pt]{
	\newdimen\height
	\newdimen\width
	\setbox0=\hbox{$#2$}
	\height=\ht0
	\width=\wd0
	\hspace{1pt}
	\overbracket[0.5pt][1pt]{\hspace{#1} \smash{#2} \rule[0.9\height]{0pt}{0pt} 
	}
	\hspace{1pt}
}

\begin{document}

\title[Operations on trees]{Structural theory of trees: III.\ Operations on trees. Preservation properties}

\author{Valentin Goranko}
\address{Stockholm University, and University of the Witwatersrand (visiting professor)}
\email{valentin.goranko@philosophy.su.se}

\author{Ruaan Kellerman}
\address{University of Pretoria}
\email{ruaan.kellerman@up.ac.za}

\author{Alberto Zanardo}
\address{University of Padova}
\email{alberto.zanardo@unipd.it}


\begin{abstract}
A tree is a connected partial ordering in which every element has a linearly ordered set of predecessors.  In this paper, we continue our earlier investigation of the structural theory of trees by introducing and studying some basic natural operations on trees, including sums, products, and shuffles. We establish some basic properties of these operations and examine the conditions under which various branching and completeness properties of trees are preserved under them.
\end{abstract}

\maketitle

\section{Introduction}
\label{sec:intro} 
By a `tree' we mean a connected partial ordering in which every element has a linearly ordered set of predecessors (i.e., smaller elements). Trees are very natural structures that arise in many and various situations and have a broad range of applications across mathematics, computer science, game theory, decision theory, linguistics, philosophy, and other fields.

This paper continues the line of research developed in the papers \cite{GorankoKellermanZanardo2022a} (where some of the aforementioned applications are discussed) and \cite{GorankoKellermanZanardo2022b}. The former paper focused on general structural properties of trees and the latter focused on completions and completeness properties of trees. Our study of trees is essentially order-theoretic\footnote{We note that in our definition and study of trees we do not assume well-foundedness, which is a standard assumption in the prevailing tradition of set-theoretic studies of trees, generalizing and extending the theory of ordinals, cf.~e.g.~\cite{Jech}, \cite{Todorcevic}.} and the theory of trees developed in the series  in \cite{GorankoKellermanZanardo2022a} and \cite{GorankoKellermanZanardo2022b}  extends quite non-trivially the theory of linear orderings comprehensively developed in \cite{Rosenstein}.

\subsection*{Contributions and structure of the paper}
In the present paper we continue our development and exploration of the structural theory of trees. 
We first provide the necessary terminology and notation in Section \ref{sec:prelim}. 
Then  we define and study the basic natural operations on trees, including:  
\begin{itemize}
\item 
\emph{products of trees with families of linear orders} in Section \ref{sec:products-lin}; 

\item 
\emph{grafting and sums of families of trees} in Section \ref{sec:sums};  

\item 
three types of \emph{products of families of trees}, viz. 
 \emph{grafting products}, \emph{lexicographic products}, and \emph{path-products},    
in Section \ref{sec:products-trees}; 

\item 
and  \emph{shuffles of families of trees} 
in Section \ref{sec:Shuffles}. 
\end{itemize}
 Each of these extends in a conservative but non-trivial way the respective operation on linear orderings studied in \cite{Rosenstein}. We establish some basic properties for each of these operations and also examine the conditions under which properties studied in our previous papers are preserved under these operations.


Our motivation for the present studies has so far been mostly theoretical, initially based on the  natural drive to extend important results from the structural and logical theories of linear orderings in \cite{Rosenstein} to trees. From a more general perspective, the study of natural operations on structures has been instrumental and extremely fruitful in algebra, witnessed by the structural theories of groups, rings, modules etc.  Even more generally, the study of operations on structures has been  fundamental in universal algebra, in particular for characterisations of varieties, quasi-varieties, and other important types of classes of algebraic structures by means of closures under substructures, morphisms, products, limits, etc. 
We say a bit more on how the developments and results in the present work can be applied further in the concluding Section \ref{sec:concluding}.  
%

\section{Preliminaries} 
\label{sec:prelim}

 We define here some basic notions on trees, also to fix notation and terminology. The reader may also consult \cite{GorankoKellermanZanardo2022a} and \cite{GorankoKellermanZanardo2022b}, as well as  \cite{Jech}, \cite{KellermanThesis} and \cite{Kellerman2018} for further details.

A subset $A$ of a strict partial ordering  $\left(X;<\right)$
 is \defstyle{downward-linear} if for every $x \in A$, the set $\{ y \in A : y < x \}$ is linear;  
 it is \defstyle{downward-connected} if, for every $x,y \in A$, there exists $z \in A$ such that $z \leqslant x$ and $z \leqslant y$ (where $x \leqslant y$ is defined, as usual, as $x < y$ or $x=y$).  
 A \defstyle{forest} is a 
 non-empty 
 downward-linear partial order.  A \defstyle{tree} is a downward-connected forest.
A  \defstyle{subtree}   
of a forest 
$\forestf = \left(F;<\right)$ 
is any substructure $\tree = \left(T;<\restriction_T\right)$ of $\forestf$ which is a tree, i.e.,  where $T$ is a non-empty downward-connected subset of $F$ and $<\restriction_T$ is the restriction of $<$ to  $T$. Maximal subtrees of $\forestf$ are called \defstyle{components} of   $\forestf$, and they form a partition of   $\forestf$.

When different trees (or forests) are considered in the same construction, we tacitly assume, e.g., that the tree $\tree_i$ is $(T_i;<_i)$, and that the index $i$ in $<_i$ will sometimes be omitted when the context rules out any possible confusion.

The elements of a tree $\left(T;<\right)$  are called \defstyle{nodes} or \defstyle{points}. 
If a tree has a $<$-minimal node, then it is unique (by downward-connectedness)  and is called the \defstyle{root} of the tree. The $<$-maximal nodes in a tree (if there are any) are called \defstyle{leaves} of that tree.

Next, we define various notions and notation in terms of an arbitrarily fixed tree $\tree = \treet$. 
First, for any nodes $\ndt, \ndu \in T$ we define $\ndt \smile \ndu$ to mean that $\ndt < \ndu$ or $\ndt = \ndu$ or $\ndu < \ndt$. If this holds, we say that $\ndt$ and $\ndu$ are \defstyle{comparable} nodes.
If $\ndt < \ndu$, 
the intervals $(\ndt,\ndu)$, $(\ndt,\ndu]$, $[\ndt,\ndu)$ and $[\ndt,\ndu]$ are defined as usual. 
For instance, if $\ndt < \ndu$ then $(\ndt,\ndu] := \{ x \in T : \ndt < x \leqslant u \}$, etc. 
 We also define the sets $\tl{T}{\ndt} := \{ x \in T : x < \ndt\}$, $\tleq{T}{\ndt} := \{ x \in T : x \leqslant \ndt \}$, $\tg{T}{\ndt} := \{ x \in T : \ndt < x \}$ and $\tgeq{T}{\ndt} := \{ x \in T : \ndt \leqslant x \}$. 
 We will use analogous notation for the respective substructures (as partial orders) of the tree $\tree$ over these sets, for instance,  $\tl{\tree}{\ndt}$ denotes $\left(\tl{T}{\ndt};<\restriction_{\tl{T}{t}}\right)$, etc.  

For  non-empty subsets $A, B \subseteq T$ we define  $A < B$ (resp. $A \leqslant  B$, $A > B$, $A \geqslant B$) when $x<y$ (resp. $x \leqslant y$, $x > y$, $x \geqslant  y$) for all $x \in A$ and $y \in B$. 
 Instead of $\{x\} < B$ we will also write $x < B$, and similarly for other relations and singleton sets.
Then, we define the sets $\tl{T}{A} := \{ x \in T : x < A \}$ and likewise $\tleq{T}{A}$, $\tg{T}{A}$, $\tgeq{T}{A}$.  The substructures of $\trt$ that have these sets as their underlying sets will be denoted as $\trt^{<A}$, $\trt^{\leqslant A}$, $\trt^{>A}$ and $\trt^{\geqslant A}$ respectively.

More generally, given any non-empty subset $A$ of $T$, $\trt^A$ will denote the structure $\left(A;<\restriction_{A}\right)$.

Note that, for any $A \not=\emptyset$, $\tl{\tree}{A}$ and  $\tleq{\tree}{A}$ are linear orders and that $\tg{T}{A}$ and $\tgeq{T}{A}$ are empty when $A$ is not linearly ordered.  In general, if $A$ is linearly ordered then $\tg{\tree}{A}$ and $\tgeq{\tree}{A}$ are forests, while for every node $\ndt$, $\tgeq{\tree}{\ndt}$ is a tree that is rooted at $\ndt$. Note that $\tg{T}{\ndt} = \emptyset$ if and only if  $\ndt$ is  a leaf in $\tree$.

For any function $f$ with domain $T$ and any $\ndt \in T$, we write $f_{< \ndt}$, $f_{\leqslant \ndt}$, $f_{> \ndt}$, and $f_{\geqslant \ndt}$ for the restrictions of $f$ to, respectively, $\tl{\tree}{\ndt}$, $\tleq{\tree}{\ndt}$, $\tg{\tree}{\ndt}$, and $\tgeq{\tree}{\ndt}$.

A set of nodes $\patha$ is  \defstyle{downward-closed} (resp. \defstyle{upward-closed}) if $z \in \patha$ whenever  $z < y$ (resp. $y < z$) for some $y \in \patha$. A non-empty downward-closed and linearly ordered set of nodes  is called a \defstyle{stem}.  
A stem that is maximal under inclusion is called a \defstyle{path}.\footnote{In \cite{GorankoKellermanZanardo2022a} and \cite{GorankoKellermanZanardo2022b} stems are assumed to be bounded above, so in those papers paths are not stems. However, the present definition of a path is the same as that in \cite{GorankoKellermanZanardo2022a} and \cite{GorankoKellermanZanardo2022b}.} 
Note that a path contains all nodes that are comparable with every node in that path.
Stems that are not paths will also be called \defstyle{proper stems}.
A non-empty upward-closed and bounded below  subset  of a path  is called a \defstyle{branch}. We denote by $\Stems(\tree)$ the set of stems in $\tree$, and by $\Paths(\tree)$ the set of paths in $\tree$. 
Lastly, the set of paths containing the node $\ndt$ (resp. the stem $\stem$) will  be denoted by $\Paths_\ndt$ (resp. $\Paths_\stem$).  

A set of nodes $\patha$ is called \defstyle{convex} if $z \in \patha$ whenever $x,y \in \patha$ and $x < z < y$.  
A convex linearly ordered set of nodes is called a \defstyle{segment}. 
A \defstyle{bridge} is a non-empty segment  $\patha$ such that, for every path $\pathp$, either $\patha \subseteq \pathp$ or $\patha \cap \pathp$ is empty. A segment $\patha$ is called a \defstyle{furcation} when it is not a bridge. 
Note that every singleton set of nodes $\{ t \}$ is a bridge. 

Every node $\ndt$ in the tree $\tree$ is contained in a unique maximal bridge, which will be denoted  as $\bridget$ (recall that $\{ t \}$ is a bridge). The \defstyle{condensation} (or \defstyle{condensation quotient}) of the tree $\tree$ is the structure $\bridgetree := \left(\bridgeT;<\right)$, where  $\bridgeT := \left\{ \bridget : t \in T \right\}$ and the relation $<$ is the extension of the tree relation to sets, that is: $\bridget < \bridgev$ if $\nds < \ndw$ for all $\nds \in \bridget$ and $\ndw \in \bridgev$. We say that $\tree$ is \defstyle{condensed}
if $\tree \cong \bridgetree$.  As shown in \cite[Section 4]{GorankoKellermanZanardo2022a}, the structure $\bridgetree$ is a condensed tree for each tree $\tree$.

A path $\pathp$ in a tree  is called \defstyle{singular} if there exists
$\ndt \in \pathp$ such that $\tree^{\geqslant \ndt}$ is linear. Otherwise $\pathp$ is called \defstyle{emergent}. Then $\pathp$ is singular iff, for some $\ndt$ in it, $\Paths_\ndt = \{\pathp\}$ or,  equivalently, $\pathp^{\geqslant \ndt}$ is a bridge.

A set $X$ of nodes is an \defstyle{antichain} if $x \not\smile y$ for all $x \not=y$ in $X$. Note that the intersection of an antichain $X$ and a linearly ordered set $Y$ of nodes is either a singleton or the empty set. 

We say that the paths $\patha_{1}$ and $\patha_{2} $ in the tree $\tree$ are \defstyle{undivided at the proper stem} $\stem \subseteq \patha_{1} \cap \patha_{2}$, denoted $\patha_{1} \curlyvee_{\stem} \patha_{2}$,  
iff  $\patha_{1} \cap \patha_{2} \cap \tg{T}{\stem} \neq \emptyset$.  
Otherwise, 
$\patha_{1}$ and $\patha_{2}$ are \defstyle{branching at} $\stem$. 
If $\stem = \tleq{T}{\ndt}$ is a proper stem, we will say that $\patha_{1}$ and $\patha_{2}$ are undivided, or branching, at $\ndt$, and $\curlyvee_{\stem}$ will  also be written $\curlyvee_{t}$. The relation $\curlyvee_{\stem}$ is an equivalence relation for every $\stem$ and the equivalence class of the path $\patha$ will be denoted by $[\patha]_{\curlyvee_{\stem}}$.

We say that $\tree$ is \defstyle{branching$_{1}$} at $\stem$ iff  $\curlyvee_{\stem}$ has more than one equivalence class. In \cite[Section 3]{GorankoKellermanZanardo2022a} a different notion of branching is also considered: $\tree$ is \defstyle{branching$_{2}$} at $\stem$ iff   every node from $\tg{T}{\stem}$ has an incomparable node in $\tg{T}{\stem}$. Proposition~3.8 in that work shows that the former notion is properly stronger than the latter: {branching$_{1}$} implies {branching$_{2}$}, but  
{branching$_{2}$} does not imply {branching$_{1}$}. We will say that $\tree$ is \defstyle{not branching} at $\stem$ if $\tree$ is neither branching$_{1}$ nor branching$_{2}$ at $\stem$.

A tree $\tree$ is called \defstyle{downward discrete} when every non-root node in it
has an immediate predecessor. $\tree$ is called \defstyle{weakly upward discrete} when
every non-leaf node has an immediate successor, and \defstyle{upward discrete}
when, for every path $\pathp$, every non-leaf node in $\pathp$ has an immediate
successor belonging to $\pathp$. $\tree$ is called \defstyle{weakly discrete} when it is both
downward discrete as well as weakly upward discrete, and \defstyle{discrete} when
it is both downward discrete and upward discrete.

\smallskip
In \cite{GorankoKellermanZanardo2022b} we have considered various notions of completeness for trees. For the purposes of the present work,  we will restrict our attention only to the first two of those notions.  A tree $\tree$ is:

\begin{description}
	\item[\cmp{1}] \defstyle{Dedekind complete} when every non-empty set of nodes that is boun\-ded below, has an infimum;

	\item[\cmp{2}] \defstyle{pathwise Dedekind complete} when for every path $\pathp$ and each non-empty set $X \subseteq \pathp$ that is bounded below, $X$ has an infimum in $\pathp$.
	
	\smallskip
	
	\noindent Note that \cmp{2} is equivalent to:
	
	\smallskip
	
	\item[\cmp{$2^{\prime}$}]
		for every path $\pathp$ and each non-empty set $X \subseteq \pathp$ that is bounded above, $X$ has a supremum in $\pathp$.		
	
\end{description}

Theorem~3.1 in \cite{GorankoKellermanZanardo2022b} shows that \cmp{1} is properly stronger than \cmp{2}.

\section{Products of trees with families of linear orders}
\label{sec:products-lin} 

Unless otherwise indicated, all partial  orders (and, in particular, all linear orders) considered hereafter are assumed non-empty.

For sets $A$ and $B$, the \terminology{cartesian product}\index{cartesian product} of $A$ and
$B$ is denoted as $A \times B$\addsymbol{$X \times Y$}. 
Given partial orders $\mathfrak{A} := (A; <_A)$ and $\mathfrak{B} := (B; <_B)$,
the
\terminology{lexicographical product}\index{lexicographical product} of $\mathfrak{A}$ and $\mathfrak{B}$ is
the partial order 
$\mathfrak{A} \times_{\mathrm{lex}} \mathfrak{B} = (A \times B, <_{\mathrm{lex}})$, where, for any $(x_1,y_1), (x_2,y_2) \in A \times B$: 
\begin{displaymath}
	(x_1,y_1) <_{\mathrm{lex}} (x_2,y_2) \ \mbox{ iff } \  
	x_1 <_A x_2 \ \textnormal{or both} \
	x_1 = x_2 \ \textnormal{and} \ y_1 <_B y_2.
\end{displaymath}

\begin{definition}
\label{def:prod_trees_linear_orders}
	Let $\tree = (T; <_T)$ be a tree, let $\mathcal{L} = \{ (L_i; <_i) : i \in I \}$ be a family  
	of   linear orders, and let $f : T \rightarrow \mathcal{L}$ be a function.  The
	\terminology{$f$-product of $\tree$ with $\mathcal{L}$}\index{product!{$f$-product}} is the
	structure $\tree \times_f \mathcal{L} =
	\left(T\times_f\mathcal{L}; < \right)$\addsymbol{$T\times_f\mathcal{L}$},
	defined as follows:
	\begin{description}
		\item[(i)]
			$T \times_f \mathcal{L} :=
			\bigcup_{x \in T} \left( \{ x \} \times \left| f(x) \right| \right)$, where $|f(x)|$ denotes the underlying set of the linear order $f(x)$; we will sometimes write just $f(x)$ instead of  $|f(x)|$.
		\item[(ii)]
			for any $(x_1,y_1), (x_2,y_2) \in T \times_f \mathcal{L} $,
			\begin{displaymath}
				(x_1,y_1) < (x_2,y_2) \ \mbox{ iff } \ 
				x_1 <_T x_2 \ \textnormal{or both} \
				x_1 = x_2 \ \textnormal{and} \ y_1 <_{f(x_1)} y_2.
			\end{displaymath}
	\end{description}

\end{definition}

In the sequel, when the expression $\tree \times_f \mathcal{L}$ is used, it will be understood that $\mathcal{L}$ is a family of  linear orders and that $f$ is a function from $T$ into $\mathcal{L}$.
For $A \subseteq T$ the set 	$\bigcup_{x \in A} \left( \{ x \} \times \left| f(x) \right| \right)$ will be denoted by $A \times_f \mathcal{L} $. 

\begin{remark}
\label{rem:products}
	Suppose there exists $L \in \mathcal{L}$ such that $f(x) = L$ for all $x \in T$.  Then
	$\tree \times_f \mathcal{L} = \tree \times_{\mathrm{lex}} L$. 
\end{remark}


\begin{example} \label{ch2:Ex:f-Product}
	Consider the tree $\tree$ as depicted in Figure \ref{ch2:Fig:f-Product} and let 
	$\mathcal{L} := \{ \omega, \omega^{\star} \}$, where $\omega^{\star}$ is the reverse order
	$(\N;>)$ of $\omega$.  Define $f : T \rightarrow \mathcal{L}$ as $f(a_i) = \omega^{\star}$ when $i \in \{4,6,8\}$, and $f(a_i) = \omega$ otherwise.  The $f$-product of $\tree$ with $\mathcal{L}$ is shown in Figure \ref{ch2:Fig:f-Product}.  The tree $\tree \times_f \mathcal{L}$ can be seen as consisting of the linear order $\omega \cdot 3$, with two copies of $\zeta$, and one copy of $\omega^{\star}$, adjoined to it.
	\begin{figure}[ht]
		\begin{center}
			\includegraphics[scale=0.25]{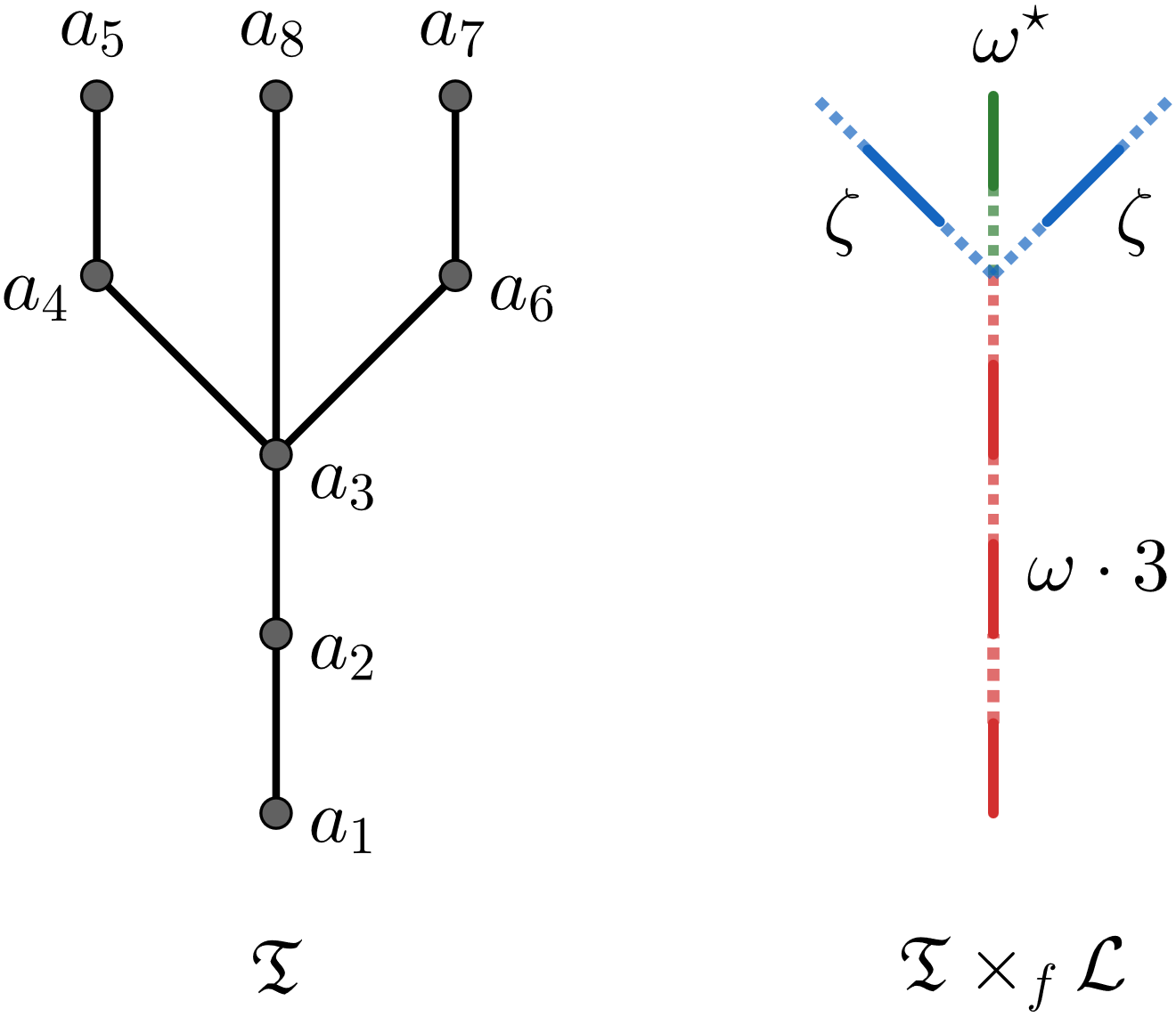}
		\end{center}
		\caption{The $f$-product of $\tree$ with $\mathcal{L}$ (see Example \ref{ch2:Ex:f-Product}).\label{ch2:Fig:f-Product}}
	\end{figure}
\end{example}

\begin{proposition}
\label{prop:products1}
	Let $\tree = (T; <_T)$ be a tree, let $\mathcal{L}$ be a family of  linear orders, and let
	$f : T \rightarrow \mathcal{L}$ be a function.  Then $\tree \times_f \mathcal{L} = \left(T\times_f\mathcal{L}; < \right)$ is a tree.
	Moreover, the paths in $\tree \times_f \mathcal{L}$ are precisely the products of paths in $\tree$ with $\mathcal{L}$, that is,   
 $\Paths(\tree \times_f\mathcal L) = \{\pathp\times_f\mathcal L : \pathp\in\Paths(\tree)\}$ 
\end{proposition}

\begin{proof}
	Let $(a,b) \in T \times_f \mathcal{L}$.  Since $\tree$ and $f(a)$ are both
	irreflexive then $a \not<_T a$ and $b \not<_{f(a)} b$.  Hence $(a,b) \not< (a,b)$.  This
	shows that $<$ is irreflexive.
	
	A key point for the other cases is that when the first coordinates coincide, comparability/transitivity is provided by the linear order \(f(a)\); otherwise it is provided by the corresponding property of \(T\).
	
	For the case of transitivity, let $(a_1,b_1),(a_2,b_2),(a_3,b_3) \in T \times_f \mathcal{L}$ with
	$(a_1,b_1) < (a_2,b_2)$ and $(a_2,b_2) < (a_3,b_3)$.  Then either $a_1 <_T a_2$ or
	both $a_1 = a_2$ and $b_1 <_{f(a_1)} b_2$, and either $a_2 <_T a_3$ or both $a_2 = a_3$ and
	$b_2 <_{f(a_2)} b_3$.  In all of these cases $(a_1,b_1) < (a_3,b_3)$, hence $<$ is transitive.
	
	To show that $\tree \times_f \mathcal{L}$ is downward-linear, let
	$(a_1,b_1),(a_2,b_2),(a_3,b_3) \in T \times_f \mathcal{L}$ with
	$(a_1,b_1),(a_2,b_2) < (a_3,b_3)$.  Then either $a_1 <_T a_3$ or both $a_1 = a_3$ and
	$b_1 <_{f(a_1)} b_3$, and either $a_2 <_T a_3$ or both $a_2 = a_3$ and
	$b_2 <_{f(a_2)} b_3$.  Again, in each case we get $(a_1,b_1) \smile (a_2,b_2)$, hence
	$\tree \times_f \mathcal{L}$ is downward-linear.

	To show that $\tree \times_f \mathcal{L}$ is downward-connected, let $(a_1,b_1),(a_2,b_2) \in T \times_f \mathcal{L}$.  Since $\tree$ is
	downward-connected, there exists $a_3 \in \tree$ such that $a_3 \leqslant_T a_1,a_2$.  Let
	$b_3$ be any element in $f(a_3)$ such that, if $a_3 = a_1$ then
	$b_3 \leqslant_{f(a_1)} b_1$, and if $a_3 = a_2$ then $b_3 \leqslant_{f(a_2)} b_2$.  Then
	$(a_3,b_3) \leqslant (a_1,b_1),(a_2,b_2)$, so $\tree \times_f \mathcal{L}$ is
	downward-connected.

Finally, to show that $\Paths(\tree\times_f\mathcal L) = \{\pathp\times_f\mathcal L :\pathp\in\Paths(\tree)\}$, first note that every path in $\tree \times_f \mathcal{L}$ projects on a path in $\tree$. The linearity of the projection is by definition of $<$ in $\tree \times_f \mathcal{L}$ and the maximality follows from the fact that,
if a path $\pathp$ in $\tree\times_f\mathcal L$ contains a point
$(x,y)$, then the maximality of  $\pathp$ forces it to contain the entire set $\{x\}\times f(x)$, 
because that set is linearly ordered and every point of it is comparable with every point on 
$\pathp$.

Conversely, for every path $\pathp$ in $\tree$ the product $\pathp\times_f\mathcal L$ is linearly ordered in $T\times_f\mathcal L$, by definition of $<$ in $\tree \times_f \mathcal{L}$, and adding any new node to $\pathp\times_f\mathcal L$ would project on a node in  $\tree$  that is not in $\pathp$ but is comparable with every node in $\pathp$, which would contradict the assumption that  $\pathp$ is a path.
\end{proof}

\begin{proposition} \label{ch2:Prop:DecomposeIntoF-Product}
	Let $\tree$ be a tree.  Let $\bridgetree$ be the condensation of $\tree$ and let
	$\mathcal{L} := \{ \bridge{x} : x \in T \}$ be the family of  linear orders consisting of all the
	maximal bridges in $\tree$.  Let $f : \bridgetree \rightarrow \mathcal{L}$ be given by $f(\bridge{x}) =\bridge{x}$.
	Then $\tree \cong \bridgetree \fprod \, \mathcal{L}$.
\end{proposition}

\begin{proof}
	The map $\ndt \mapsto (\bridget, \ndt)$ defines an isomorphism from $\tree$ to $\bridgetree \fprod \, \mathcal{L}$.  To verify that, note that 
	$t<u$ iff  $\bridget < \bridgeu$,  or $\bridget= \bridgeu$ and $t<u$  inside the bridge.
This explicitly relates the tree order with the lexicographic order in the
product.	 
\end{proof}

\begin{corollary}
	Every tree can be expressed in the form $\tree \fprod \mathcal{L}$ for some condensed tree $\tree$,
	family of linear orders $\mathcal{L}$, and function $f : \tree \rightarrow \mathcal{L}$.
\end{corollary}

\begin{lemma} \label{ch2:Lem:SegmentsBetweenTreesAndCondensations}
	Let $\tree := \left(T;<_T \right)$ 
	be a tree, let $\mathcal{L}$ be a family of  linear orders, and let
	$f : \tree \rightarrow \mathcal{L}$ be a function.  Let $A \subseteq T$ and define $B := \bigcup_{x \in A} \left(\{x\} \times f(x)\right)$.
	\begin{description}
		\item[(i)]
			$A$ is linear in $\tree$ if and only if $B$ is linear in $\tree \fprod \mathcal{L}$.
		\item[(ii)]
			If $A$ is convex (respectively downward-closed, upward-closed) in $\tree$ then $B$
			is convex (respectively downward-closed, upward-closed) in $\tree \fprod \mathcal{L}$.
		\item[(iii)] 
			If $A$ is a segment (respectively proper stem, 
			or path) in $\tree$ then $B$ is a segment (respectively proper stem, 
			or path) in $\tree \fprod \mathcal{L}$.
		\item[(iv)]
			If $A$ is a bridge in $\tree$ then $B$ is a bridge in $\tree \fprod \mathcal{L}$.
		\item[(v)]
			If $A$ is a maximal bridge in $\tree$ then $B$ is a maximal bridge in $\tree \fprod \mathcal{L}$.
		\item[(vi)]
			Every maximal bridge in $\tree \fprod \mathcal{L}$ has the form $\bigcup_{x \in X} \left( \{ x \} \times f(x) \right)$ for some maximal bridge $X \subseteq T$.
	\end{description}
\end{lemma}

\begin{proof}
	(i) \ Straightforward.
	
	(ii) \ Assume $A$ is convex in $\tree$.  Let $(a_1,b_1), (a_2,b_2) \in B$ and let
	$(a_3,b_3) \in \left| \tree \fprod \mathcal{L} \right|$ with
	$(a_1,b_1) < (a_3,b_3) < (a_2,b_2)$.  The four possibilities are tabulated below:
	\begin{center}
		\begin{tabular}{|c|c|c|} \hline
			& $a_3 <_T a_2$ & $a_3 = a_2$, $b_3 <_{f(a_3)} b_2$ \rule[-2mm]{0mm}{0mm}\rule[3.5mm]{0mm}{0mm} \\ \hline
			$a_1 <_T a_3$ & $a_3 \in A$ & $a_3 \in A$ \rule[-2mm]{0mm}{0mm}\rule[3.5mm]{0mm}{0mm} \\ \hline
			$a_1 = a_3$, $b_1 <_{f(a_1)} b_3$ & $a_3 \in A$ & $a_3 \in A$ \rule[-2mm]{0mm}{0mm}\rule[3.5mm]{0mm}{0mm} \\ \hline
		\end{tabular}
	\end{center}
	In each case the fact that $a_3 \in A$ means that $(a_3,b_3) \in B$, so $B$ is convex in
	$\tree \fprod \mathcal{L}$.  The arguments to show that downward-closedness and upward-closedness are preserved between
	$A$ and $B$, are similar.
	
	(iii) \ Follows using (i) and (ii) and the claim that 	
	 $\Paths(\tree\times_f\mathcal L = \{\pathp\times_f\mathcal L : \pathp\in\Paths(T)\}$ 
	 from Proposition \ref{prop:products1}.
	
	(iv) \ Assume $A$ is a bridge in $\tree$.  By (iii), $B$ is a segment in $\tree \fprod \mathcal{L}$.  Let $\pathp$ be a path in $\tree \fprod \mathcal{L}$ such that $B \cap \pathp \neq \emptyset$, and let $(a_1,b_1) \in B \cap \pathp$.  To show that $B \subseteq \pathp$, it suffices to show that $(x,y) \smile (a_2,b_2)$ for each $(x,y) \in \pathp$ and $(a_2,b_2) \in B$.  Then, by maximality of paths, $(a_2,b_2) \in \pathp$ for every $(a_2,b_2) \in B$.
	
	Suppose, for a contradiction, that $x \not\smile_T a_2$.  Since $(a_1,b_1),(a_2,b_2) \in B$ then $(a_1,b_1) \smile (a_2,b_2)$, from which $a_1 \smile_T a_2$, hence
	$$a_1 <_T a_2 \ \ \text{or} \ \ a_2 \leqslant_T a_1.$$
	From the fact that $(a_1,b_1) \in \pathp$ we have $(x,y) \smile (a_1,b_1)$, hence $x \smile_T a_1$, hence
	$$x \leqslant_T a_1 \ \ \text{or} \ \ a_1 <_T x.$$
	Now if $a_1 <_T a_2$ and $x \leqslant_T a_1$, or if $a_2 \leqslant_T a_1$ and $a_1 <_T x$, then from the transitivity of $<_T$ we get $x \smile_T a_2$, which contradicts our assumption.  Similarly, if $a_2 \leqslant_T a_1$ and $x \leqslant_T a_1$ then by the downward-linearity of $\tree$ we have $x \smile_T a_2$, which again contradicts our assumption.  Hence it must be the case that $a_1 <_T a_2$ and $a_1 <_T x$.  But this contradicts the fact that $A$ is a bridge in $\tree$, for then, if $\pathq$ is any path in $\tree$ containing $x$ (such path exists by Zorn's Lemma), from the fact that $x \not\smile_T a_2$ we have $a_2 \not\in \pathq$, hence $A \cap \pathq \neq A$.
	
	It hence follows that $x \smile_T a_2$.  Now if $x <_T a_2$ or $a_2 <_T x$ then it follows from the definition of $\tree \fprod \mathcal{L}$ that $(x,y) \smile (a_2,b_2)$, while if $x = a_2$ then from the fact that $f(x)$ is a linear order, $y \smile_{f(x)} b_2$, hence $(x,y) \smile (a_2,b_2)$.
	
	(v) \ Follows from (iv). For, if  $B$ is not a maximal bridge in $\tree \fprod \mathcal{L}$, then any node $(x,y)$ extending $B$ to a larger bridge in $\tree \fprod \mathcal{L}$ must have $x$ not in $A$, which would imply that $A$ is either not a bridge or not a maximal one.
	
	(vi) \ Let $C$ be a maximal bridge in $\tree \fprod \mathcal{L}$ and let $(a,b) \in C$.  Since $\bridge{a}$ is a maximal bridge in $\tree$ then, from (v) we know that $D := \bigcup_{x \in \bridge{a}} \left( \{ x \} \times f(x) \right)$ is a maximal bridge in $\tree \fprod \mathcal{L}$.  Since $(a,b) \in D$ then it follows from the fact that each node in a tree is contained in a unique maximal bridge, that $C = D$, as required.
\end{proof}

\begin{corollary} \label{ch2:Cor:BridgesBetweenTreesAndCondensations}
	Let $\tree = \treet$ be a condensed tree, let $\mathcal{L}$ be a family of linear orders, and let
	$f : T \rightarrow \mathcal{L}$ be a function.  For every $x \in T$, the set
	$\{ x \} \times f(x)$ is a maximal bridge in $\tree \times_f \mathcal{L}$, and every maximal
	bridge in $\tree \times_f \mathcal{L}$ has the form $\{ x \} \times f(x)$ for some $x \in T$.
\end{corollary}

\begin{proof}
	From Proposition \ref{ch2:Prop:DecomposeIntoF-Product} and Lemma \ref{ch2:Lem:SegmentsBetweenTreesAndCondensations}.
\end{proof}

\begin{corollary} \label{ch2:Cor:Condensations_of_f-producs}
	For any tree $\tree$, a family $\mathcal{L}$ of linear orders, and a function
	$f : \tree \rightarrow \mathcal{L}$, the condensations of $\tree$ and of $\tree \times_f \mathcal{L}$ are isomorphic.  In particular, if $\tree$ is condensed then $\tree \cong \bridge{\tree \times_f \mathcal{L}}$.
\end{corollary}

\begin{proof}
	Define $g : \bridge{\tree} \to \bridge{\tree \times_f \mathcal{L}}$ by $g(\bridge{a}) = \bigcup_{x \in \bridge{a}} \left(\{ x \} \times f(x)\right)$.  It follows from Part (vi) of Lemma \ref{ch2:Lem:SegmentsBetweenTreesAndCondensations}, along with the definition of condensations, that $g$ is an isomorphism.
\end{proof}

\cut{
\begin{proposition} \label{ch2:Prop:CondensedTreeIsomorphicToCondensation} 
	Let $\tree = \treet$ be a condensed tree, let $\mathcal{L}$ be a family of  linear orders, and let
	$f : T \rightarrow \mathcal{L}$ be a function.  The function
	$g : \bridge{T \times_f \mathcal{L}} \rightarrow T$ defined as $g\left(\bridge[0pt]{(x,y)}\right) = x$ for every
	$\bridge{(x,y)} \in \bridge{\tree \times_f \mathcal{L}}$ is an isomorphism. 

\end{proposition}

\begin{proof}
	Let $\bridge{(a_1,b_1)},\bridge{(a_2,b_2)} \in \bridge{\tree \times_f \mathcal{L}}$ with
	$\bridge{(a_1,b_1)} \neq \bridge{(a_2,b_2)}$.  Then $a_1 \neq a_2$ since by Corollary
	\ref{ch2:Cor:BridgesBetweenTreesAndCondensations}, $\{ a_1 \} \times f(a_1)$ and
	$\{ a_2 \} \times f(a_2)$ are	maximal bridges in $\tree \times_f \mathcal{L}$.  Hence
	$g(\bridge{(a_1,b_1)}) = a_1 \neq a_2 = g(\bridge{(a_2,b_2)})$ and so $g$ is injective.
	
	Next let $a \in \tree$ and $b \in f(a)$.  Then $g(\bridge{(a,b)}) = a$ hence $g$ is surjective.
	
	Finally, for $\bridge{(a_1,b_1)}\bridge{(a_2,b_2)} \in \bridge{\tree \times_f \mathcal{L}}$, note that
	\begin{eqnarray*}		
		g(\bridge{(a_1,b_1)}) <_T g(\bridge{(a_2,b_2)}) & \Leftrightarrow & a_1 <_T a_2 \\
			& \Leftrightarrow & (a_1,b_1) < (a_2,b_2) \ \textnormal{and} \ a_1 \neq a_2 \\
			& \Leftrightarrow & \bridge{(a_1,b_1)} < \bridge{(a_2,b_2)} \\
			&	& \textnormal{(from Proposition \ref{ch2:Prop:Results-on-condensed-trees}} \\
			& & \ \textnormal{and Corollary \ref{ch2:Cor:BridgesBetweenTreesAndCondensations})}.
	\end{eqnarray*}
	Hence $g$ is an isomorphism.
\end{proof}
}

\begin{proposition}
For $n=1,2$, the tree $\tree$ is branching$_n$ at the proper stem $\stem$ if and only if $\tree \times_f \mathcal{L}$ is branching$_n$ at $\stem \times_f \mathcal{L}$.
\end{proposition}

\begin{proof}
First, note that  $(t,x)> \stem \times_f\mathcal L$ iff $t > \stem$.

For $n=1$ we prove that the paths $\pathp$ and $\pathq$ in $\tree$ are undivided at the stem $\stem$ if and only if $\pathp \times_f \mathcal{L}$ and $\pathq \times_f \mathcal{L}$ are undivided at
$\stem \times_f \mathcal{L}$. 

The implication from the left to the right is trivial.  For the converse, assume that $(\ndt, y) \in (\pathp \times_f \mathcal{L}) \cap (\pathq \times_f \mathcal{L})$ and $(\ndt, y) > \stem \times_f \mathcal{L}$. This implies $\ndt \in  \pathp \cap \pathq$, $ \stem \times_f \mathcal{L} \subseteq (\pathp \times_f \mathcal{L}) \cap (\pathq \times_f \mathcal{L})$, and hence $\stem \subseteq \pathp \cap \pathq$. If  $\ndt \not> \stem$, then $\ndt \in \stem$ and $(\ndt, y) \in \stem \times_f \mathcal{L}$, which contradicts the  assumption that $(t,y)>S\times_f\mathcal L$.

Assume now that $\tree$ is \emph{branching}$_2$ at $\stem$ and consider any $(\ndt, x) > \stem \times_f \mathcal{L}$. Then $\ndt > \stem$ and, by the assumption, there exists a node $\ndu > \stem$ such that $\ndu \not\smile \ndt$. For every $y \in f(\ndu)$, we have $(\ndu, y) > \stem \times_f \mathcal{L}$ and $(\ndu, y) \not\smile (\ndt, x)$.

Conversely, assume that $\tree \times_f \mathcal{L}$ is \emph{branching}$_2$ at $\stem \times_f \mathcal{L}$ and assume $\ndt > \stem$. For any $x \in f(\ndt)$, we have $(\ndt, x) > \stem \times_f \mathcal{L}$ and hence there exists $(\ndu, y) > \stem \times_f \mathcal{L}$ such that  $(\ndt, x) \not\smile (\ndu, y)$, which implies $\ndt \not\smile \ndu$ and $\ndu > \stem$.
\end{proof}

\begin{proposition}

If  $\tree \times_f \mathcal{L}$ is Dedekind complete, respectively pathwise Dede\-kind complete, then $\tree $ is Dedekind complete, respectively pathwise Dedekind complete. 
\end{proposition}

\begin{proof}
Assume that $\tree \times_f \mathcal{L}$  is Dedekind complete and consider any non-empty  subset $X$ of $T$ that is bounded below. If $X$ has a minimum in $\tree$, nothing is to be proved. Otherwise, $\ndt < X$ for every lower bound $\ndt$ of $X$, which implies $(\ndt, x) < (\ndu, y)$ for every $x \in f(\ndt)$, $\ndu \in X$, and $y \in f(\ndu)$. Then $X \times_f \mathcal{L}$ is also bounded below. Let $(\ndv_0, z_0)$ be its infimum. We claim that $\ndv_0 = \inf(X)$. Observe first that $\ndv_0 \leqslant \ndu$ for all $\ndu \in X$. Let $\ndv$ be another lower bound of $X$ and assume $\ndv \not\leqslant \ndv_0$, which implies $\ndv_0 < \ndv$ and $(\ndv_0, z_0) < (\ndv, z)$ for all $z \in f(\ndv)$. Since $X$ has no minimum, we have also that, for all $z \in f(\ndv)$, $(\ndv, z)$ is a lower bound of $X \times_f \mathcal{L}$, so a contradiction is obtained.

The proof for pathwise Dedekind completeness is similar. Fix a path $\pathp$ of $\tree$ and a non-empty \(X\subseteq \pathp\) bounded below
in $\pathp$. If \(X\) has no minimum, then \(X\times_f\mathcal L\) is bounded below in
the path \(\pathp\times_f\mathcal L\) of \(\tree \times_f\mathcal L\); take its infimum in that product path and project to the first coordinate. Then repeat the lower-bound argument from the Dedekind-complete case inside \(P\).
\end{proof}

The converse implication is easily seen to be false, even when all the elements of $\mathcal{L}$ are Dedekind complete linear orders. Consider for instance the Dedekind complete tree $\tree$ consisting of two elements $\ndt < \ndu$ and assume that $\mathcal{L} = \{\mathbb{R}\}$, so that $f(\ndt) = f(\ndu)= \mathbb{R}$. Then $\tree \times_f \mathcal{L}$  is not (pathwise) Dedekind complete. 
Indeed, the subset $X=\{u\}\times\mathbb R$ 
of $\tree \times_f \mathcal{L}$ is bounded below by every point in the lower copy
\(\{t\}\times\mathbb R\), but it has no greatest lower bound, since the lower
copy of \(\mathbb R\) has no maximum.

\section{Grafting and sums of trees}
\label{sec:sums} 

\cut{
\begin{enumerate}
\item  Take any set of trees, and form the forest of its disjoint union. 

\item Take a  tree $\tree$, a set of stems $\Pi$ in $\tree$ and a family of forests $\mathcal{F}$ indexed with $\Pi$. Then graft on top of every stem $\pi \in \Pi$ a copy of the forest $\mathcal{F}_{\pi}$ in such a way that the nodes in $\mathcal{F}_{\pi}$ are greater than all nodes on the stem $\pi$ and incomparable with every other node in the tree. 

An important particular case: Take a  tree $\tree$, a set of paths $\Pi$ in $\tree$ and a family of forests $\mathcal{F}$ indexed with $\Pi$. Then graft ion top of every path $\pi \in \Pi$ a copy of the forests $\mathcal{F}_{\pi}$. 

\item  Take a  tree $\tree$, a bridge $B$ in $\tree$, and a family of linear orders $\mathcal{C}$ indexed with $B$. Then replace $B$ in $\tree$ by the ordered sum of $\mathcal{C}$. 

A more general and streamlined version: do the same simultaneously on any family of bridges. 

Equivalently (check!): take the condensation of the tree and replace each node in it by a suitable linear order. 
\end{enumerate}
}

The ordered sum of partial orders is a well-defined operation (see, e.g., \cite{Rosenstein} for sums of linear orders). However, that operation need not produce trees when applied to trees:  if the sum of two partial orders $\tree_1 = (T_1;<_1)$ and $\tree_2 = (T_2;<_2)$, with $T_1$ and $T_2$ disjoint, is defined to have underlying set $T_1 \cup T_2$, and with order relation given by
$${<_1} \cup {<_2} \cup \{(x,y) : x \in T_1 \text{ and } y \in T_2\},$$
then this sum will be downward-linear only if $\tree_1$ is linear.  Here we introduce a natural tree-preserving sum operation. 
 
\begin{figure}[ht]
	\begin{center}
		\includegraphics[scale=0.095]{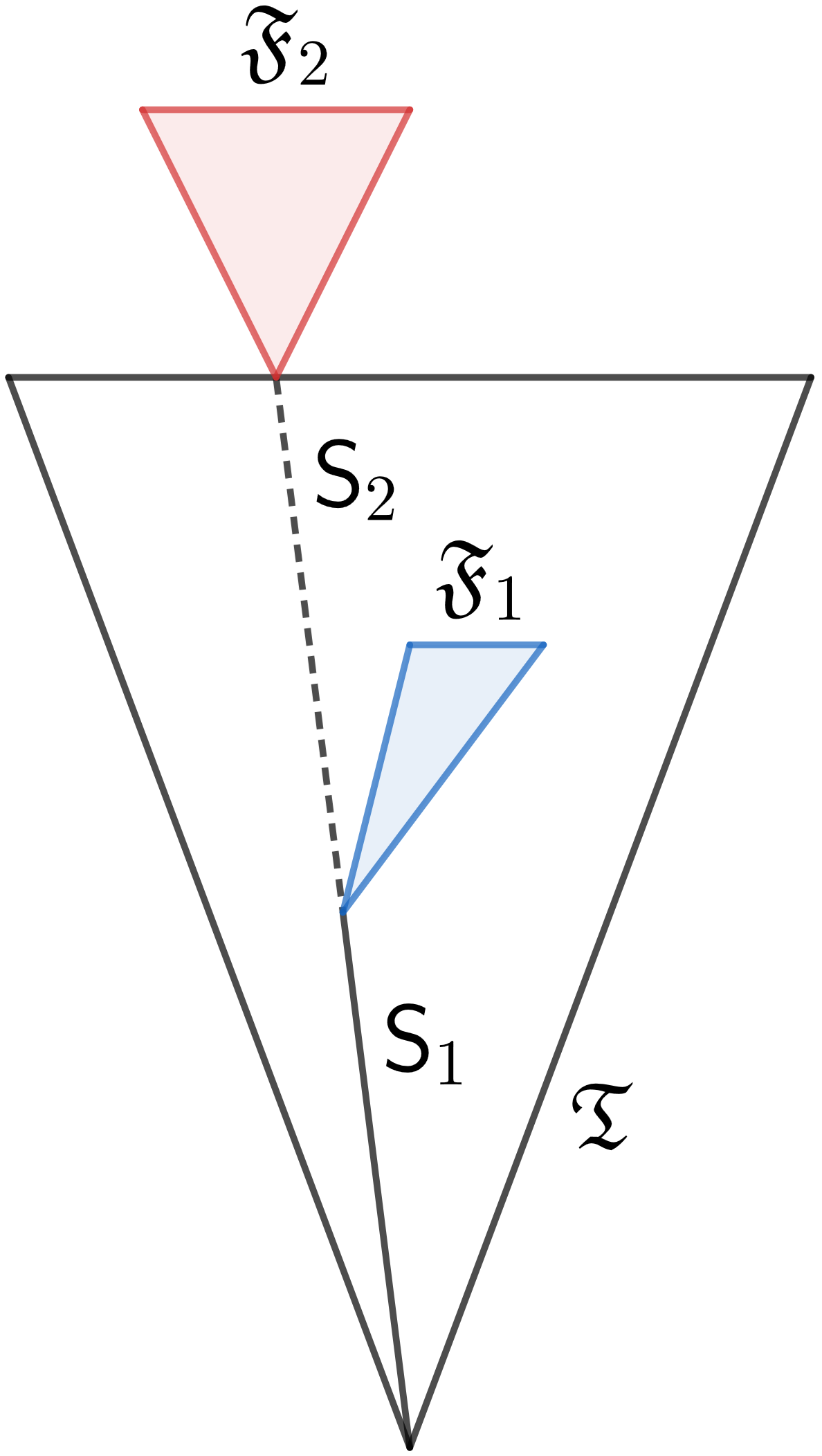}
	\end{center}
	\caption{An example of the tree $\graft[\trscl \oplus \forclassf]$ described in Definition \ref{def:grafting} for $\trscl = \{\stem_1,\stem_2\}$ and $\forclassf = \{\forestf_1,\forestf_2\}$.  Here $\stem_1$ is a stem and $\stem_2$ is a path. \label{Fig:Grafting}}
\end{figure}

First, we introduce a more general construction:
take a  tree $\tree$, 
a set $\trscl$  of stems in $\tree$, and a family $\mathcal{F}$ of forests indexed by $\trscl$. 
Then we graft above every stem $\stem \in \trscl$ a copy of the forest $\forestf_{\stem} = (F_{\stem};<_{\stem})$ in such a way that the nodes in $F_{\stem}$ are ordered amongst each other by $<_{\stem}$, the nodes in $F_{\stem}$ are greater than every node of the stem $\stem$, and the nodes in $F_{\stem}$ are incomparable with every node in $T \setminus \stem$ and every node in $F_{\stemr}$ for $\stemr \neq \stem$.  This operation is depicted in Figure \ref{Fig:Grafting}.  Here is the formal definition:

\begin{definition}[Grafting of trees]
\label{def:grafting}
	Let $\trscl  = \{\stem_i \mid  i \in I \}$ be a family of pairwise distinct stems in $\tree$ and $\forclassf  = \{\forestf_i =  (F_{i}; <_i) \mid i \in I \}$ be a family of pairwise disjoint non-empty forests, indexed by the same set $I$, and such that $T \cap F_i = \emptyset$ for each $i \in I$. 
Then we define the \defstyle{grafting of the forests from $\forclassf$ above the stems from $\trscl$ in the tree $\tree$} 
to be the structure 
	\[
	\graft[\trscl \oplus \forclassf] = 
	 \left( \tgraft[{\trscl} \oplus {\forclassf}] ; < \right),
	 \]
	defined as follows:
	\begin{enumerate}
		\item[(i)]
			$ \tgraft[{\trscl} \oplus {\forclassf}] :=
			T \cup \bigcup_{i \in I}  F_i$;
			
		\item[(ii)]
			for any $a,b \in \tgraft[{\trscl} \oplus {\forclassf}]$:   
				$a < b$ \ iff \\ 
				$a,b \in T \mbox{ and } a <_{T} b$, \\  or 
				$a\in \stem_i$ and $b \in F_i$, for some $i \in I$, \\ or   
				$a, b \in F_i$ and $a <_{i} b$, for some $i \in I$.  
	\end{enumerate}

\end{definition}

\begin{proposition}\label{prop:grafting_is_a tree}
$\graft[{\trscl} \oplus {\forclassf}]$ is a tree and it is rooted if and only if $\tree$ is rooted. 
\end{proposition}

\begin{proof}
The irreflexivity of $<$ follows from the irreflexivity of $<_T$ and each $<_i$.

To establish transitivity of $<$, let $a, b,$ and $c$ be elements of $\tgraft[{\trscl} \oplus {\forclassf}]$. Assume  $a<b<c$. If $c \in T$, then $a$ and $b$ belong to $T$ too, and hence $a < c$ follows from the transitivity of $<_T$. Similarly, if $a \in F_i$, then $b,c \in F_i$ too, and $a < c$ follows from the transitivity of $<_i$. The conditions $a<b$, $a \in F_i$, and $b \in F_j$ imply $i=j$, in which case the transitivity of $<$ follows from the transitivity of $<_i$.
If $a \in T$ and $c \in F_i$, then either $b \in \stem_i$ or $b \in F_i$. In both cases $a \in \stem_i$ and hence $a < c$. This concludes the proof that $<$ is transitive.

Assume now $a < c$ and $b < c$. If $c \in T$, then the downward-linearity of $<_T$ implies that either $a<b$, or $b< a$, or $a=b$. If $c \in F_i$, then we can reach the same conclusion by observing that either $a, b \in F_i$ (so that the downward-linearity of $<_i$ can be used), or $a \in F_i$ and $b \in \stem_i$, or  $b \in F_i$ and $a \in \stem_i$, or $a,b \in \stem_i$.

For downward-connectedness, given $a,b \in \tgraft[{\trscl} \oplus {\forclassf}]$, choose $a_0,b_0 \in T$ with $a_0 \leqslant a$ and $b_0 \leqslant b$.  Since $\tree$ is downward-connected, some $c \in T$ satisfies $c \leqslant_T a_0,b_0$, hence $c \leqslant a,b$, as required.

Now if $\tree$ has a root $r$ then for each $\stem_i \in \trscl$ it holds that $r \in \stem_i$, hence $r < t$ for each $t \in F_i$, from which it follows that $r$ is the root of $\graft[{\trscl} \oplus {\forclassf}]$.  Conversely, suppose that $\graft[{\trscl} \oplus {\forclassf}]$ has a root $r$.  Choose $t \in T$ with $t \leqslant r$.  The minimality of $r$ gives $t = r$, so $r \in T$, from which it follows that $r$ is also the root of $\tree$.\end{proof}

Note that the grafting operation extends readily to the case where $\tree$ is a forest.  In this case however, $\graft[{\trscl} \oplus {\forclassf}]$ will be a forest, not a tree.

\begin{proposition}\label{prop:stems_and_paths_in_grafting}
Every stem $\stem$ in $\graft[{\trscl} \oplus {\forclassf}]$ is either a stem in $\tree$ or has the form $\stem_i \cup \patha$, where $\patha$ is a stem  in $\forestf_i$.  Conversely, every stem in $\tree$ is a stem in $\graft[{\trscl} \oplus {\forclassf}]$, and for any stem $\patha$ in $\forestf_i$, the set $\stem_i \cup \patha$ is a stem in $\graft[{\trscl} \oplus {\forclassf}]$.  In particular, $\stem$ is a path in $\graft[{\trscl} \oplus {\forclassf}]$ if and only if either $\stem \not\in \trscl$ and $\stem$ is a path in $\tree$, or $\stem$ has the form $\stem_i \cup \patha$ for some path $\patha$ in $\forestf_i$.
\end{proposition}

\begin{proof}
	Let $\stem$ be a stem in $\graft[{\trscl} \oplus {\forclassf}]$.  If $\stem \subseteq T$ then $\stem$ is a stem in $\tree$.  Otherwise, let $b \in \stem \cap F_i$ for some $i$.  Since $\stem$ is linear then $\stem \cap (T \setminus \stem_i) = \emptyset$ and $\stem \cap F_j = \emptyset$ for each $j \neq i$.  Downwards-closedness gives $\stem_i \subseteq \stem$.  Letting $\patha = \stem \cap F_i$, it follows that $\patha$ is a stem in $\forestf_i$ and $\stem = \stem_i \cup \patha$.
	
	It is straightforward to see that every stem in $\tree$, and every set $\stem_i \cup \patha$, with $\patha$ a stem in $\forestf_i$, is a stem in $\graft[{\trscl} \oplus {\forclassf}]$.
	
	Finally, if $\stem$ is a path in $\graft[{\trscl} \oplus {\forclassf}]$ then $\stem$ is either a stem in $\tree$, or $\stem = \stem_i \cup \patha$ for some stem $\patha$ in $\forestf_i$.  Since $\stem$ cannot be extended upwards in $\graft[{\trscl} \oplus {\forclassf}]$, it follows that if $\stem$ is a stem in $\tree$ then $\stem \not\in \trscl$ and $\stem$ is a path in $\tree$, while if $\stem = \stem_i \cup \patha$ for some stem $\patha$ in $\forestf_i$ then $\patha$ will have to be a path in $\forestf_i$.  The proof of the converse of this statement is straightforward.\end{proof}

We will often apply the grafting operation when $\trscl$ is a set of (some or all) paths in the tree $\tree$. Then $\graft[\trscl \oplus \forclassf]$ grafts the forests from $\forclassf$ above the respective paths, thus extending the tree upward by attached forests.
If every structure in $\forclassf$ is an isomorphic copy of the same forest $\forestf$, we will denote the resulting tree by $\graft[\trscl^{\forestf}]$. 
If, in addition, $\trscl$ is the set of all paths in $\tree$, we call the resulting tree the \defstyle{(ordered) sum} of $\tree$ and $\forestf$, and will denote it by $\tree \oplus \forestf$. 

\medskip
Some further particular cases and examples of this operation include:
\begin{enumerate}
\item  Suppose $\forclassf$ consists of linear orders. In this case, $\graft[{\trscl} \oplus {\forclassf}]$ is obtained from $\tree$ by adding a new branch $\forestf_i$ extending $\stem_i$ for each $i \in I$. In particular, if $\trscl$ is the set of all paths in $\tree$ and $\forclassf$ is the singleton family $\{\mathfrak{L}\}$, the construction produces what we can call an ``eventually $\mathfrak{L}$-tree". 

\item Suppose $\tree$ is a linear order and $\forclassf$ consists of a single forest $\forestf$.
Then, writing $\mathsf{T}$ for the unique path in $\tree$, $\graft[\{ \mathsf{T} \} \oplus \forclassf] $ is a tree with a `trunk' $\mathsf{T}$. 
In particular, when $\forestf$ is also a linear order, $\graft[\{ \mathsf{T} \} \oplus \forclassf] $ is simply the ordered sum of these linear orders.  
\end{enumerate}

For  a family $\trscl = \{\stem_ i  \mid  i \in I \}$ of stems in the tree $\tree$ and a family $\forclassf  = \{\forestf_i  \mid i \in I \}$  of forests, we can consider the families $\bridge{\trscl}$ and $\bridge{\forclassf}$ of the corresponding condensations.
By 
Proposition 4.10 in \cite{GorankoKellermanZanardo2022a}, $\bridge{\trscl}$ is a family of stems in $\bridge{\tree}$. Then, we may compare $\bridge{\graft[\trscl \oplus \forclassf]}$ and $\graft[\bridge{\trscl} \oplus \bridge{\forclassf}]$. A first problem, though, comes from the definition of grafting itself because
we can have $\bridge{\stem_i} = \bridge{\stem_j}$ for some $i\not= j$. Then, it makes sense to consider the grafting $\graft[\bridge{\trscl} \oplus \bridge{\forclassf}]$ only if the stems $\bridge{\stem_i}$ are pairwise distinct. This happens, for instance, when $\tree$ is condensed. Even in this case the grafting of condensations can be different from the condensation of the grafting. A simple counterexample is obtained by taking $\tree$ to be the one-element tree and $\forclassf$ to consist of a single one-element forest. Then, we have only one possible choice for the set $\trscl$,  which is isomorphic to  $\bridge{\trscl}$, and similarly $ \forclassf \simeq  \bridge{\forclassf}$. The grafting $\graft[\trscl \oplus \forclassf]$ is a two-element tree, and hence the same holds for $\graft[\bridge{\trscl} \oplus \bridge{\forclassf}]$. But $\bridge{\graft[\trscl \oplus \forclassf]}$ is a one-element tree.

\smallskip
Let $\stem$ be a proper stem in 
$\graft[\trscl \oplus \forclassf]$.  It is straightforward to see that if $\stem$ is a proper stem in $\tree$ and $\stem \not\in \trscl$, then $\tree$ is branching$_1$ at $\stem$ if and only if $\graft[\trscl \oplus \forclassf]$ is branching$_1$ at $\stem$, and if $\tree$ is branching$_2$ at $\stem$ then so is $\graft[\trscl \oplus \forclassf]$.  However, $\graft[\trscl \oplus \forclassf]$ may be branching$_2$ at $\stem$ even when $\tree$ is not.  For an example of this, consider $\tree = (\mathbb{Q};<)$ and let $a$ be an irrational number.  Let $\stem = \{ q \in \mathbb{Q} : q < a \}$ and for each rational $r > a$, define $\stem_r = \{ q \in \mathbb{Q}: q < r \}$.  Take $\trscl = \{ \stem_r : r \in \mathbb{Q} \ \text{with} \ r > a \}$ and for each rational $r > a$, take $\forestf_r$ to be the singleton forest.  Then $\tree$ is not branching$_2$ at $\stem$, while $\graft[\trscl \oplus \forclassf]$ \emph{is} branching$_2$ at $\stem$.

It is easily seen that if $\stem = \stem_i \cup \patha$ for a proper stem $\patha$ in $\forestf_i$, then the forest $\forestf_i$ is branching$_1$ (resp.\ branching$_2$) at $\patha$ if and only if $\graft[\trscl \oplus \forclassf]$ is branching$_1$ (resp.\ branching$_2$) at $\stem$. Thus, by Proposition~\ref{prop:stems_and_paths_in_grafting}, the only remaining case is when $\stem$ is an element of $\trscl$.

Since the stems  in $\tree$ are also stems  in $\graft[\trscl \oplus \forclassf]$, it is easily verified that, if $\tree$ is branching$_1$ (resp.\ branching$_2$) at $\stem$, then $\graft[\trscl \oplus \forclassf]$ is branching$_1$ (resp.\ branching$_2$) at $\stem$, too. The converse implications do not hold.  Easy counterexamples can be found by considering cases where $\tree$ does not branch at $\stem$.

\smallskip

Finally, the completeness properties of $\tree$ and  $\forclassf$ do not transfer to $\graft[\trscl \oplus \forclassf]$. A  simple counterexample is the following. Let $\tree$ and $\forestf$ both be isomorphic to the set of real numbers with its usual ordering, and let $\stem$ be the stem in $\tree$ consisting of the set of real numbers less than $0$.  Then $\tree$ and $\forestf$ are both Dedekind complete and pathwise Dedekind complete.  However, $\graft[\{\stem\} \oplus \{\forestf\}]$ contains the path $(\stem;<) + \forestf$, which is not Dedekind complete since the set $F$ in it has no infimum.  Therefore $\graft[\{\stem\} \oplus \{\forestf\}]$ is neither pathwise Dedekind complete nor Dedekind complete.


\section{Products of trees}
\label{sec:products-trees} 


Here we introduce and study four generally distinct product operations on trees: besides \emph{$f$-products} of trees with linear orders introduced in Section \ref{sec:products-lin}, here we also define 
\emph{grafting products}, \emph{lexicographic products}, and \emph{path-products}. Each of these has its natural motivation, some useful preservation properties and potential applications, which will be explored in a follow-up paper. 

As with sums, the well-defined operation of lexicographic products of partial orders  
does not always produce trees when applied to trees. 
Here we first identify the precise conditions under which a lexicographic product of trees is a tree 
(Proposition \ref{prop:lex-products=trees}) and show that it extends the product of trees with single linear orders.  Then we introduce a more general, still natural operation of path-products of trees always producing forests, and identify 
natural necessary and sufficient conditions 
for that product to be  a tree (Proposition~\ref{prop:path-products=trees}).

\subsection{Grafting products of trees}
\label{subsec:grafting-products-trees} 

\begin{figure}[ht]
	\begin{center}
		\includegraphics[scale=0.25]{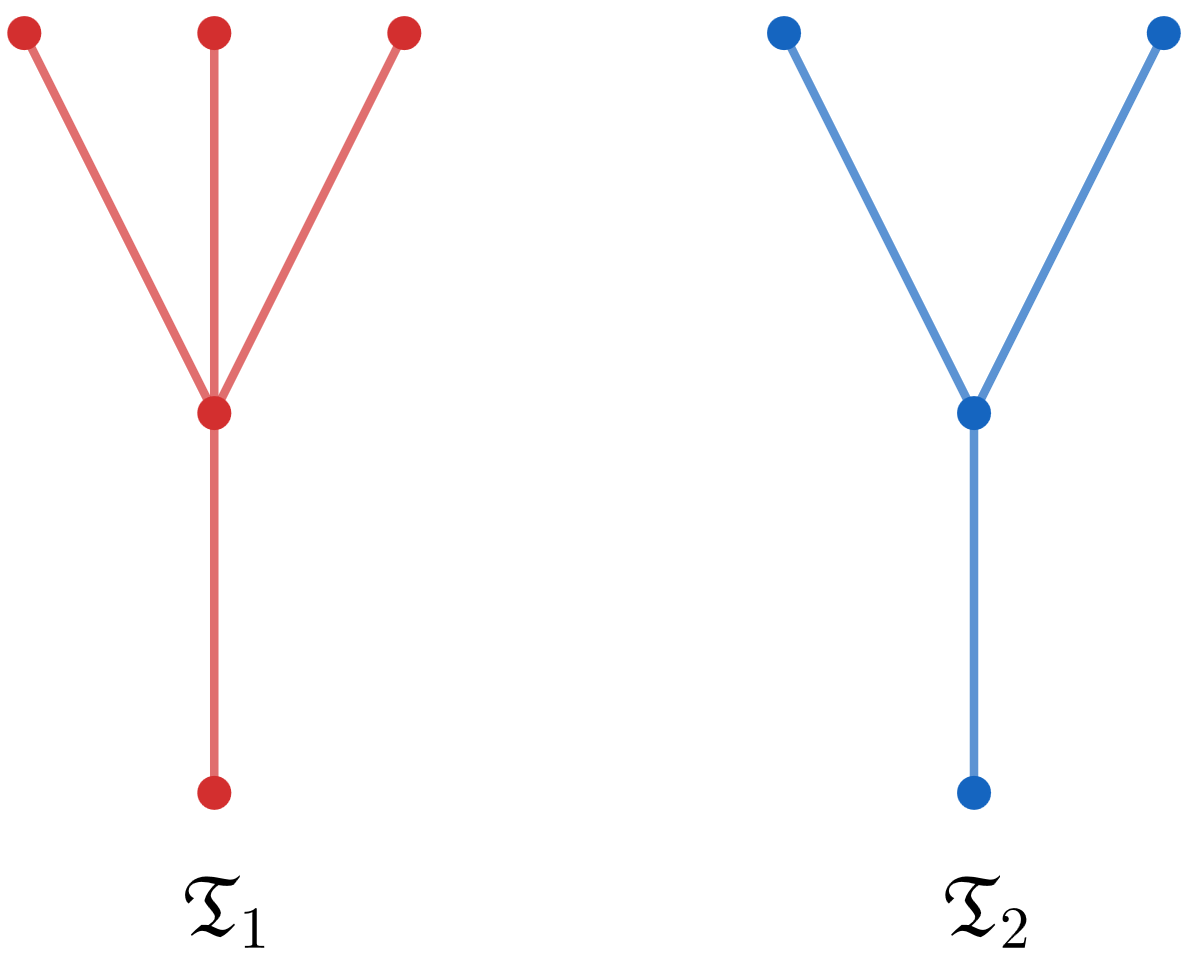}
		\hspace{1cm}
		\includegraphics[scale=0.25]{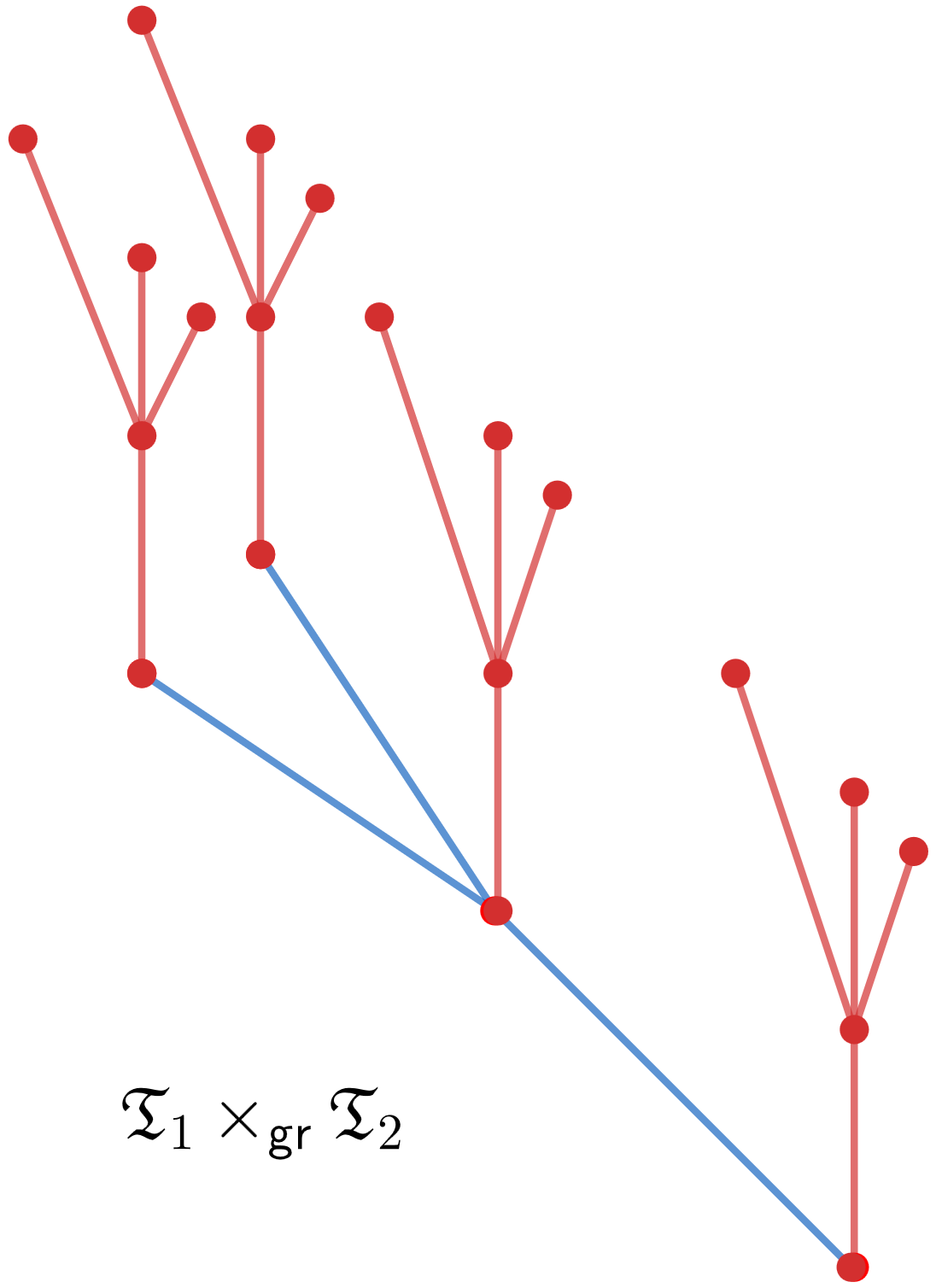}
	\end{center}
	\caption{An example of the tree $\tree_{1} \gprod \tree_{2}$ described in Definition \ref{def:grafting-product}. \label{Fig:Grafting-product}}
\end{figure}

The first product operation on trees we consider reflects the intuition of grafting a copy of the first tree above every node of the second tree. Here is a geometric intuition of this product: consider the tree $\tree_2$ drawn in the $xy$-plane of a 
three-dimensional space. Then replace each node $\ndt \in \tree_2$ by a copy of $\tree_1$ growing ``vertically" from the $xy$-plane into the third dimension.  This construction is illustrated in Figure \ref{Fig:Grafting-product}.
The grafting can be done by either planting the entire copy of $\tree_1$ above each node $\ndt$ of $\tree_2$, or,  when $\tree_1$ is rooted, by identifying the root of that copy of $\tree_1$ with the node $\ndt$.  Both versions have technical advantages and disadvantages and neither seems always better, so the definition of grafting product given below splits into two cases. 

\begin{definition}[Grafting product of trees] 
\label{def:grafting-product}
	Let $\tree_{1} = (T_{1}; <_{1})$ and $\tree_{2} = (T_{2}; <_{2})$ be trees.  
	The \defstyle{grafting product \index{grafting-product!{of forest}} of $\tree_{1}$ over $\tree_{2}$} is defined as the structure 
	 $\tree_{1} \gprod \tree_{2}  =
	\left(T_{1} \gprod T_{2} ; <_{\gprod} \right)$,  as follows:
	\begin{description}
		\item[Case 1:]  $\tree_{1}$ is a rooted tree with root $\ndr$. 
		
		Then  
		$T_{1} \gprod T_{2} = T_{1} \times T_{2} $ and  
		
			for any $(\nds_1,  \nds_2), (\ndt_1,  \ndt_2)  \in T_{1} \gprod T_{2}$: 
				$(\nds_1,  \nds_2) <_{\gprod} (\ndt_1,  \ndt_2)$  \ iff \\  
				(i) $\nds_2 <_{2} \ndt_2$ and $\nds_1 = \ndr$,  or \\ 
				(ii) $\nds_2 = \ndt_2$ and $\nds_1 <_{1} \ndt_1$.  	
				
		\item[Case 2:]  Otherwise, $\tree_{1} \gprod \tree_{2} = \graft[\trscl^{\tree_1}]$, where $\trscl = \{\tleq{\tree_2}{\ndt} \mid \ndt \in T_2\}$. 
	\end{description}
\end{definition}

Then, in Case~2,  pairwise disjoint copies of $\tree_1$ are grafted above each stem $\tleq{\tree_2}{t}$. 
This definition can be extended in a natural way by replacing $\tree_1$ and $\tree_2$ with forests.

\begin{proposition} 
\label{prop:grafting-products1}

\begin{description}

\item[(i)] $\tree_{1} \gprod \tree_{2}$ is a tree;
\item[(ii)] $\tree_{1} \gprod \tree_{2}$ is rooted if and only if $\tree_{2}$ is rooted.

\end{description}
\end{proposition}

\begin{proof}
(i) If Case~2 of the definition above applies, the thesis follows from Proposition~\ref{prop:grafting_is_a tree}.  Then we assume that $\tree_1$ is a rooted tree with root $r$.

\smallskip
The relation $<_{\gprod}$ is irreflexive since $<_1$ and $<_2$ are irreflexive. To prove the  transitivity of this relation assume that $(\nds_1,  \nds_2) <_{\gprod} (\ndt_1,  \ndt_2) <_{\gprod} (\ndv_1,  \ndv_2)$. We distinguish three cases.

\noindent
Case a.1: $\nds_1 =r $ and $\nds_2 = \ndt_2 $. Then $\ndr <_1 \ndt_1 \not=\ndr$. The assumption $(\ndt_1,  \ndt_2) <_{\gprod} (\ndv_1,  \ndv_2)$ implies $\ndt_2 = \ndv_2$ and $\ndt_1 <_1 \ndv_1$ and hence $\nds_2 = \ndv_2$ and $\nds_1 <_1 \ndv_1$.

\noindent
Case a.2: $\nds_1 =r $ and $\nds_2 <_2 \ndt_2 $. Then $\ndt_2 <_2 \ndv_2$ or $\ndt_2 = \ndv_2$ according to whether $\ndt_1 = r$ or not. In both cases we can conclude $\nds_2 <_2 \ndv_2$ and hence  $(\nds_1,  \nds_2) <_{\gprod} (\ndv_1,  \ndv_2)$.

\noindent
Case a.3:  $\nds_1 \not=r $. Then $\ndt_1 \not=r $ and hence $\nds_2 = \ndt_2 = \ndv_2$ and $\nds_1 <_1 \ndt_1 <_1 \ndv_1$.  In this case as well we can conclude $(\nds_1,  \nds_2) <_{\gprod} (\ndv_1,  \ndv_2)$.

\smallskip
Assume now  $(\nds_1,  \nds_2) <_{\gprod} (\ndv_1,  \ndv_2) $ and $(\ndt_1,  \ndt_2) <_{\gprod} (\ndv_1,  \ndv_2)$. For the down\-ward-linearity three cases can be considered.

\noindent
Case b.1: $\nds_1 = r = \ndt_1$. Then $\nds_2 <_2 \ndv_2$ and $\ndt_2 <_2 \ndv_2$. By the downward-linearity of $<_2$, either $\ndt_2 <_2 \nds_2$, or $\nds_2 <_2 \ndt_2$, or $\nds_2 = \ndt_2$, which implies $(\nds_1,  \nds_2) <_{\gprod}  (\ndt_1,  \ndt_2)$, or $(\ndt_1,  \ndt_2) <_{\gprod}  (\nds_1,  \nds_2)$, or $(\nds_1,  \nds_2) =  (\ndt_1,  \ndt_2)$.  
 
\noindent
Case b.2: $\nds_1 = r \not= \ndt_1$. In this case we have $\nds_2 <_2 \ndv_2 = \ndt_2$ and hence 
$(\nds_1,  \nds_2) <_{\gprod}  (\ndt_1,  \ndt_2)$. The case $\nds_1 \not= r = \ndt_1$ is analogous.

\noindent
Case b.3: $\nds_1 \not= r$ and $\ndt_1 \not= r$. Then $\nds_2 = \ndv_2 = \ndt_2$ and $(\nds_1,  \nds_2) <_{\gprod}  (\ndt_1,  \ndt_2)$, or $(\ndt_1,  \ndt_2) <_{\gprod}  (\nds_1,  \nds_2)$, or $(\nds_1,  \nds_2) =  (\ndt_1,  \ndt_2)$ according to whether $\nds_1 <_1 \ndt_1$, $\ndt_1 <_1 \nds_1$, or $\nds_1 = \ndt_1$.

\smallskip 
The downward connectedness of  $<_{\gprod}$ can be proved as follows. Given $(\nds_1, \nds_2)$ and $(\ndt_1, \ndt_2)$, consider any $\ndv_2 \leqslant_2 \nds_2, \ndt_2$. Then, $(\ndr, \ndv_2) \leqslant_{\gprod} (\nds_1, \nds_2)$ and $(\ndr, \ndv_2) \leqslant_{\gprod} (\ndt_1, \ndt_2)$.

\smallskip\noindent
(ii) Assume that $\tree_2$ is rooted, with root $\nds$. If  $\tree_1$ is also rooted, with root $r$, then $(r, \nds)$ is the root of $\tree_{1} \gprod \tree_{2}$. If $\tree_1$ is not rooted, then Case~2 in Definition~\ref{def:grafting-product} applies and Proposition~\ref{prop:grafting_is_a tree} ensures that $\tree_{1} \gprod \tree_{2}$ is rooted.

Assume now that $\tree_2$ is not rooted. If  $\tree_1$ is not rooted too, then we can use again Proposition~\ref{prop:grafting_is_a tree}. Otherwise, if $r$ is the root of $\tree_1$,  given any $(\nds_1, \nds_2) \in T_{1} \gprod T_{2}$, we have $(r,\ndt_2) <_{\gprod} (\nds_1, \nds_2)$ for every $\ndt_2 <_2 \nds_2$.
\end{proof}

\begin{proposition}\label{prop:stems_in_grafting_prod}
Let $\tree_{1}$ be rooted with root $\ndr$ and let $\stem$ be a stem in $\tree_{1} \gprod \tree_{2}$. Then either $\stem = \{\ndr\} \times  \stem_2 $, for a stem $\stem_2$ in $\tree_2$, or there exist a stem $\stem_1$ in $\tree_1$ and an element $\ndt_2$ of $T_2$ such that $\stem = ( \stem_1 \times \{\ndt_2\} ) \cup (\{\ndr\} \times  \tl{T_2}{\ndt_2}) $.
\end{proposition} 

\begin{proof}
Let $\stem_2$ be the set of all $\ndw\in T_2$ such that $(\ndu,\ndw)\in\stem$ for some $\ndu\in T_1$. Since $\stem$ is downward closed, $\stem_2$ is a stem of $\tree_2$. If $\ndr$ is the unique element of $T_1$ such that $(\ndr,\ndw)\in\stem$ for some $\ndw\in T_2$, then $\stem=\{\ndr\}\times\stem_2$.

Assume now that there exist $\ndt_1 \neq \ndr$ and $\ndt_2$ such that $(\ndt_1,\ndt_2)\in\stem$. The linearity and downward closedness of $\stem$ imply that $\ndt_2$ is unique and that the set $\stem_1$ of all $\ndu$ such that $(\ndu,\ndt_2)\in\stem$ is a stem of $\tree_1$. It follows that $\stem$ is of the second form considered in this proposition.
\end{proof}

\begin{proposition}
\label{prop:grafting-products2}
The grafting product $\tree_{1} \gprod \tree_{2}$ preserves the following properties of $\tree_1$ and $\tree_2$, i.e., if both satisfy the property then so does $\tree_{1} \gprod \tree_{2}$.
\begin{enumerate}
\item finiteness;
\item well-foundedness;
\item downward discreteness;
\item upward discreteness if and only if $\tree_{1}$ is a rooted tree;
\item density;
\item Dedekind completeness.
\end{enumerate}
\end{proposition}

\begin{proof}
Claim 1 is trivial. 

\smallskip\noindent
2. Since we are assuming that $\tree_1$ is well-founded, and hence has a root, only Case~1 of Definition~\ref{def:grafting-product} applies. Let $\ndr$ be the root of $\tree_1$. Consider a non-empty subset $X$ of $(T_{1} \gprod T_{2})$. Let $\nds^*_1$ be a minimal element in $\{ \nds_1 \mid (\nds_1, \nds_2) \in X \textrm{ for some } \nds_2 \in T_2 \}$ and let $\nds^*_2$ be a minimal element in $\{ \nds_2 \mid (\nds^*_1, \nds_2) \in X \}$. We argue by contradiction that $(\nds^*_1, \nds^*_2)$ is minimal in $X$.  Assume $(\nds_1, \nds_2) \in X$ and $(\nds_1, \nds_2)  <_{\gprod} (\nds^*_1, \nds^*_2) $. The minimality of $\nds_1^*$ implies $\nds_1 \not<_1 \nds^*_1$. Then $\nds_2 <_2 \nds_2^*$ and $\nds_1=\ndr$, but in this case we have also $\nds_1^*=\ndr$, by the minimality of $\nds_1^*$. Hence $\nds_2 <_2 \nds_2^*$ is contradicted.

\smallskip\noindent
3.1. Assume that $\tree_1$ has root $\ndr$ and   $(\nds_1, \nds_2) <_{\gprod} (\ndt_1, \ndt_2) $.  Call $\ndt^-_1$ and $\ndt^-_2$  the immediate predecessors of $\ndt_1$ and  $\ndt_2$, respectively, if they exist. 

If $\ndt_1 \not= \ndr$, then $\ndt^-_1$ exists and we can consider $(\ndt^-_1, \ndt_2)$.  By Definition~\ref{def:grafting-product}, either $\nds_1 = \ndr$ and $\nds_2 <_2\ndt_2$, or $\nds_2 =\ndt_2$ and $\nds_1 <_1\ndt_1$.  In both cases we have $(\nds_1, \nds_2) \leqslant_{\gprod} (\ndt^-_1, \ndt_2) <_{\gprod} (\ndt_1,\ndt_2)$.

If $\ndt_1 = \ndr$, $\ndt_2$ cannot be the root of $\tree_2$ if any, because, otherwise, $(\ndt_1, \ndt_2)$ would be the root of $\left(\tree_{1} \gprod \tree_{2}\right)$. Then, we can consider $(\ndr, \ndt^-_2)$.   It is easily verified that this node is the immediate predecessor of $(\ndt_1, \ndt_2)$.

\smallskip\noindent
3.2. If $\tree_1$ is rootless, we use Case~2 in Definition~\ref{def:grafting-product}.  Let $\nds$ be any node different from the root, if there is one, in $\tree_1 \gprod \tree_2$. Observe that $\tree_1 \gprod \tree_2$ is rooted if and only if its root $\ndr$ is the root of $\tree_2$. Then, if $\nds \in T_2$, it has an immediate predecessor. The same holds if $\nds$ belongs to a copy of $\tree_1$ because this tree is rootless.

\smallskip\noindent
4. Assume first that $\tree_1$ is rooted at $\ndr$ and that $(\nds_1,\nds_2)$ is a non-leaf node of $\left(T_1 \gprod T_2\right)$.  Let $\pathp$ be any path containing $(\nds_1, \nds_2)$. According to Proposition~\ref{prop:stems_in_grafting_prod} two cases can be considered.  
\\
4.1: $\pathp = \{\ndr\} \times \patha$, where $\patha$ is a stem in $\tree_2$. Then $\nds_1 = \ndr$.  The set $\patha$ is in fact a path. Otherwise, $\patha <_2 \ndv$ for some $\ndv$, but this would imply $\pathp <_{\gprod} (\ndr, \ndv)$, contradicting the assumption that $\pathp$ is a path. Observe that $\nds_2$ is not a leaf in $\tree_2$, sincee otherwise, $(\nds_1, \nds_2)$ would be a leaf in $\left(T_1 \gprod T_2\right)$.  Writing $\nds_2^+$ for the immediate successor of  $\nds_2$ in $\patha$, we see that $(\ndr, \nds_2^+)$ is the immediate successor of $(\nds_1, \nds_2)$ in $\pathp$.
\\
4.2: $\pathp = ( \pathb \times \{\ndt_2\} ) \cup (\{\ndr\} \times  \tl{T_2}{\ndt_2}) $, for some $\ndt_2 \in T_2$ and some stem $\pathb$ in $\tree_1$. Like in the previous case, it can be easily verified that $\pathb$ is a path. Then $\nds_2 \leqslant_2 \ndt_2$. If $\nds_2 <_2 \ndt_2$, the immediate successor of $(\nds_1, \nds_2)$ in $\pathp$ is $(\ndr, \nds^+_2)$, where $\nds^+_2$ is the immediate successor of $\nds_2$ in any path in $\tree_2$ that contains $\ndt_2$. If $\nds_2 = \ndt_2$, the immediate successor of $(\nds_1, \nds_2)$ is $(\nds_1^+, \ndt_2)$, where $\nds_1^+$ is the immediate successor of $\nds_1$ in $\pathb$.
This concludes the proof of the `if' part of 4. 

\smallskip
Assume now that $\tree_1$ is not  rooted (so that every path in it has no least element) and consider a path $\pathp$ in $\left(\tree_{1} \gprod \tree_{2}\right)$. By Definition~\ref{def:grafting-product}   and Proposition~\ref{prop:stems_and_paths_in_grafting}, either $\pathp$ is a path in $\tree_2$, or it is $\tleq{T_2}{\ndt} \cup \patha$, where  $\ndt \in T_2$ and $\patha$ is a path in $\tree_1$. In the second case, $\ndt$ has no immediate successor in $\pathp$ because $\patha$ has no least element.

\smallskip\noindent
5.  If $\tree_1$ is not rooted, the density of $\tree_1 \gprod \tree_2$ is an immediate consequence of  Definition~\ref{def:grafting}. Otherwise, assume $(\nds_1, \nds_2) <_{\gprod} (\ndt_1, \ndt_2)$. If $\nds_2 <_2 \ndt_2 $ and $\nds_1 =\ndr$, the density of $\tree_2$ implies that there exists $\ndv \in T_2$ such that $\nds_2 <_2 \ndv <_2 \ndt_2$, and hence $(\nds_1, \nds_2) <_{\gprod}(\nds_1, \ndv) <_{\gprod} (\ndt_1, \ndt_2)$. If $\nds_2 = \ndt_2$, we use the density of $\tree_1$.

\smallskip\noindent
6.1. $\tree_1$ is rooted with root $\ndr$. Assume that the set $ X \subseteq \left(T_{1} \gprod T_{2}\right)$ is bounded below. This implies that also the set $X_2 = \{\nds_2  \mid (\nds_1,\nds_2) \in X \textrm{ for some } \nds_1   \}$ is bounded below in $\tree_2$. The set $X_1 = \{\nds_1  \mid (\nds_1,\nds_2) \in X \textrm{ for some } \nds_2   \}$ is bounded below because $\tree_1$ is rooted. Let $\nds_2^*$ be  $\inf(X_2)$. Two cases can be considered.
\\
Case 6.1.1: $X_2$ is a singleton set, so that $\nds_2^*$ is its only element and only  Clause~(ii) in Definition~\ref{def:grafting-product} applies when elements of $X$ are considered.  By that clause, the restriction of $<_{\gprod}$ to $X$ is isomorphic to the restriction of $<_1$ to $X_1$. Thus, if $\nds_1^*$ is $\inf(X_1)$, then $(\nds_1^*, \nds_2^*)$ is $\inf(X)$ in $\left(\tree_{1} \gprod \tree_{2}\right)$. 
\\
Case 6.1.2: $X_2$ is not a singleton set. Observe first that, from $(\nds_1, \nds_2) <_{\gprod} (\nds_1', \nds_2')$, $(\nds_1, \nds_2) <_{\gprod} (\nds_1'', \nds_2'')$, and $\nds_2' \not= \nds_2''$, we can infer $\nds_1 = \ndr$. Then, any lower bound of $X$ has the form $(\ndr, \nds_2)$ and hence $(\ndr, \nds_2^*)$ is the infimum of $X$.

\smallskip\noindent
6.2. $\tree_1$ is not rooted. The proof proceeds along lines similar to those above. Assume that the set $X$ of nodes in $\graft[\trscl^{\tree_1}]$ is bounded below. Let $X_1$ be the set of all elements of $X$ that belong to a copy of $\tree_1$, and let $X_2 = X \cap T_2$.
\\
Case 6.2.1: $X_2$ is empty, $X_1$ is nonempty and it is contained in a unique copy of $\tree_1$ in $\graft[\trscl^{\tree_1}]$, namely the one  grafted onto the stem $\tleq{T_2}{\ndt}$.  If $X_1$ is bounded below in that copy of $\tree_1$, we can use the Dedekind completeness of $\tree_1$ and conclude $\inf(X) = \inf_{\tree_1}(X_1)$. Otherwise, we have $\inf(X) = \ndt$.
\\
Case 6.2.2:  $X_2$ is nonempty or $X$ meets   distinct copies of $\tree_1$. Consider the set \\[2pt]
\centerline{$A_X := \{ \ndt \in T_2 \mid X \textrm{ meets the copy of } \tree_1 \textrm{ grafted above } \tleq{\tree_2}{\ndt} \}$}
\\[2pt]
The set $A_X \cup X_2$ is non-empty, and we can consider its infimum $\ndv$ in $\tree_2$. Given any $\ndw >_2 \ndv$, it is easily verified that $\ndw$ is not a lower bound of either $X_1$ or $X_2$. Hence, $\ndv = \inf(X)$.
\\
Case 6.2.3:  $X_1 = \emptyset$. Then, $\inf(X) = \inf_{\tree_2}( X_2)$.

\end{proof}

\subsection{Lexicographic products of trees}
\label{subsec:lexicographic-products-trees} 

\begin{figure}[ht]
		\centering

		\includegraphics[scale=0.15]{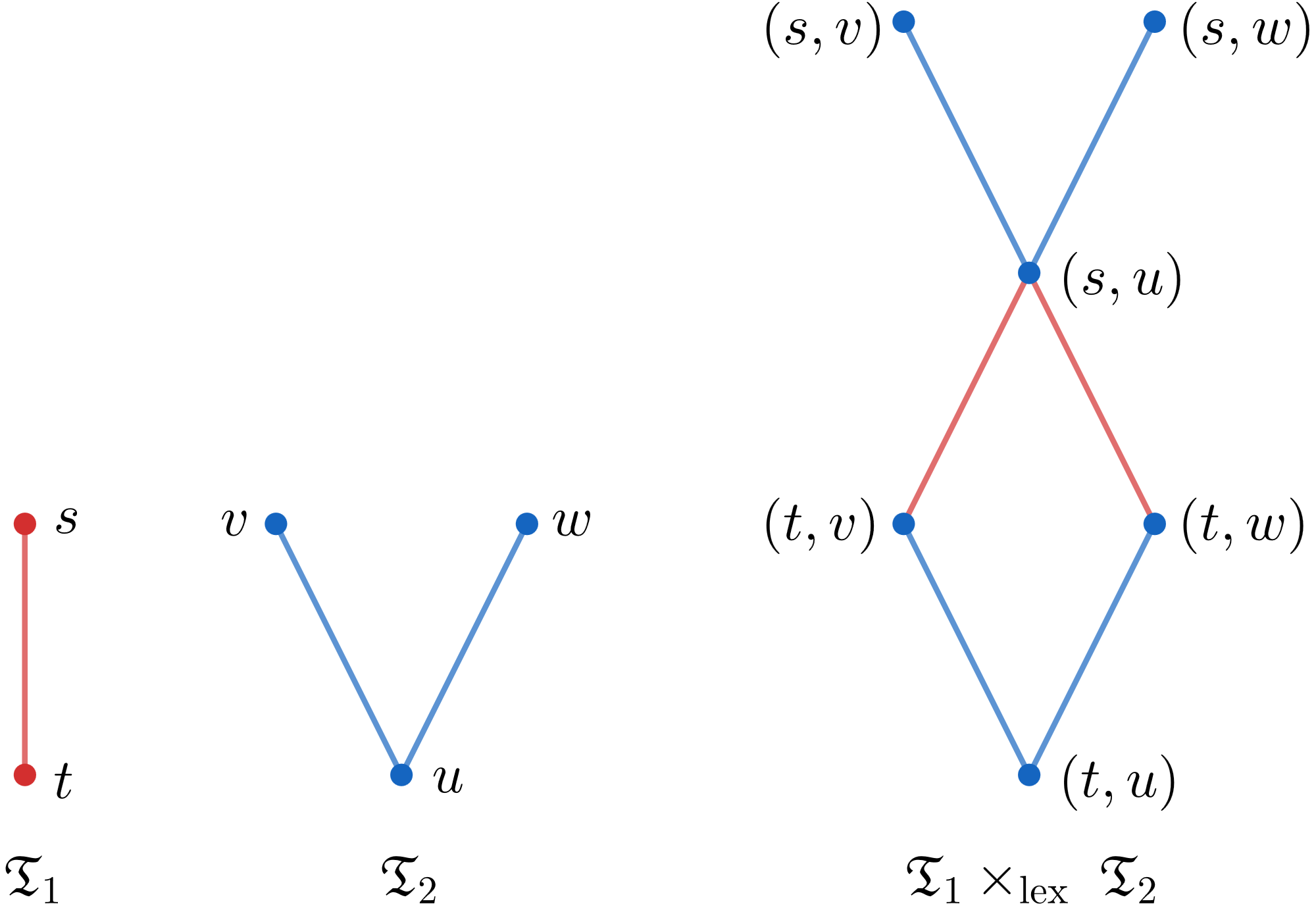}
		
		\caption{A lexicographic product of trees which is not a tree.
		\label{fig:product-trees}}
	\end{figure}

As trees are partial orderings, their lexicographic product is already defined. 
However, it is not always a tree. A smallest example is given in Figure \ref{fig:product-trees}.

\begin{proposition} 
\label{prop:lex-products=trees}
$\tree_{1} \times_{\textrm{lex}} \tree_{2}$ is a tree if and only if 
$\tree_1$ is a singleton or $\tree_2$ is a linear order.  
Moreover, in the latter case, 
$\tree_{1} \times_{\textrm{lex}} \tree_{2} = \tree_{1} \times_f \{ \tree_{2}\}$ (where $f$ is the mapping 
assigning $\tree_{2}$ to every node of $\tree_{1}$).  
\end{proposition}

\begin{proof}
For the `if' direction, see Remark \ref{rem:products}. 
For the `only if' direction: suppose neither $\tree_1$ is a singleton nor $\tree_2$ is a linear order.  Then the example of Figure \ref{fig:product-trees} embeds into $\tree_{1} \times_{\textrm{lex}} \tree_{2}$. 

\cut{
Assume $\T_1$ is not a singleton and $\T_2$ is not linear.  Since a
non-singleton tree contains comparable distinct points, choose
$x_0<x_1$ in $\T_1$.  Choose incomparable $y_0,y_1$ in $\T_2$.
Then
\[
        (x_0,y_0),\ (x_0,y_1)
\]
are incomparable predecessors of $(x_1,z)$, for any $z\in T_2$.
Hence the lexicographic product is not downward-linear and therefore
is not a tree. 
} 

\end{proof}

\subsection{Path-products of trees}
\label{subsec:path-products-trees} 

The intuition of path-products is relatively simple.  Given two trees $\tree_{1}$ and $\tree_{2}$, we construct their path-product roughly 
by replacing each node of $\tree_2$ with a copy of $\tree_1$, 
so that each node in the path-product can be reached by first selecting a node 
$\ndt$ in 
$\tree_{2}$, then a path in the copy of $\tree_{1}$ 
replacing
$\ndt$, and then following that path to reach the selected node on it. 
Thus, a path in $\tree_{1} \otimes \tree_{2}$ is constructed by taking a path in $\tree_2$ and replacing every node in it by a path in $\tree_1$, with the ordering of nodes in each copy of a path in $\tree_1$ inherited from $\tree_1$ and the ordering of nodes in different copies of paths in $\tree_1$ inherited from the respective nodes in $\tree_2$ which they have replaced.

In other words, any path in $\tree_{1} \otimes \tree_{2}$ can be described as a pair $(\patha, \varphi)$ in which $\patha$ is a path in $\tree_2$ and $\varphi$ is a function from $\patha$ into $\Paths(\tree_1)$. The elements of the path $\pathp_{(\patha, \varphi)}$ described by $(\patha, \varphi)$ can be viewed as pairs $(\ndt, \ndu)$ in which $\ndt \in \patha$ and $u \in \varphi(\ndt)$ and the order relation on $\pathp_{(\patha, \varphi)}$ is the lexicographic order (on $T_2 \times T_1$). The functions $f$ considered in the following definition are the restrictions of $\varphi$ to stems $\tl{\tree_2}{\ndt}$ with $\ndt \in \patha$.

\begin{figure}[ht]
	\begin{center}
		\includegraphics[scale=0.22]{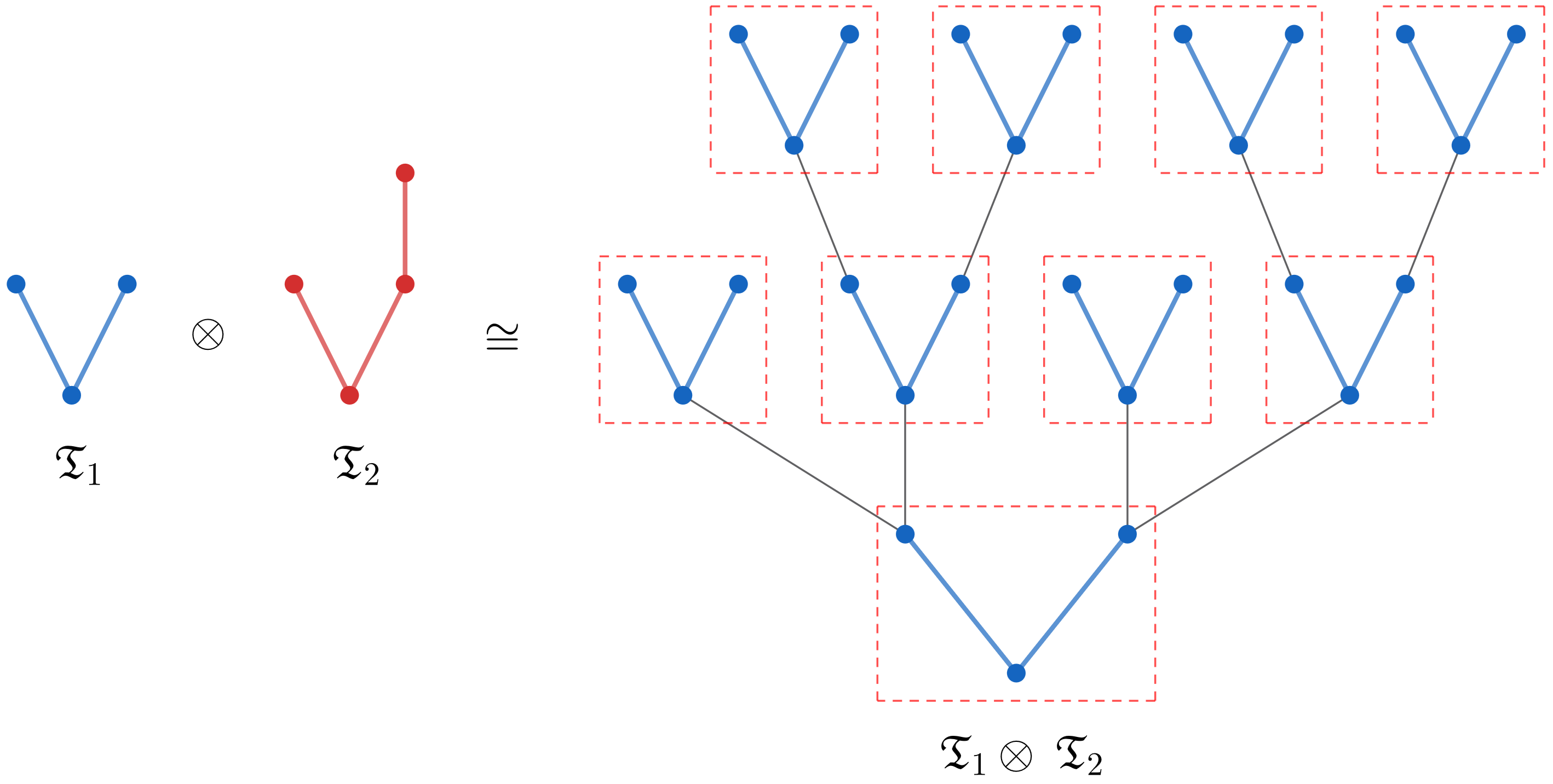}
		
		\bigskip
		
		\includegraphics[scale=0.22]{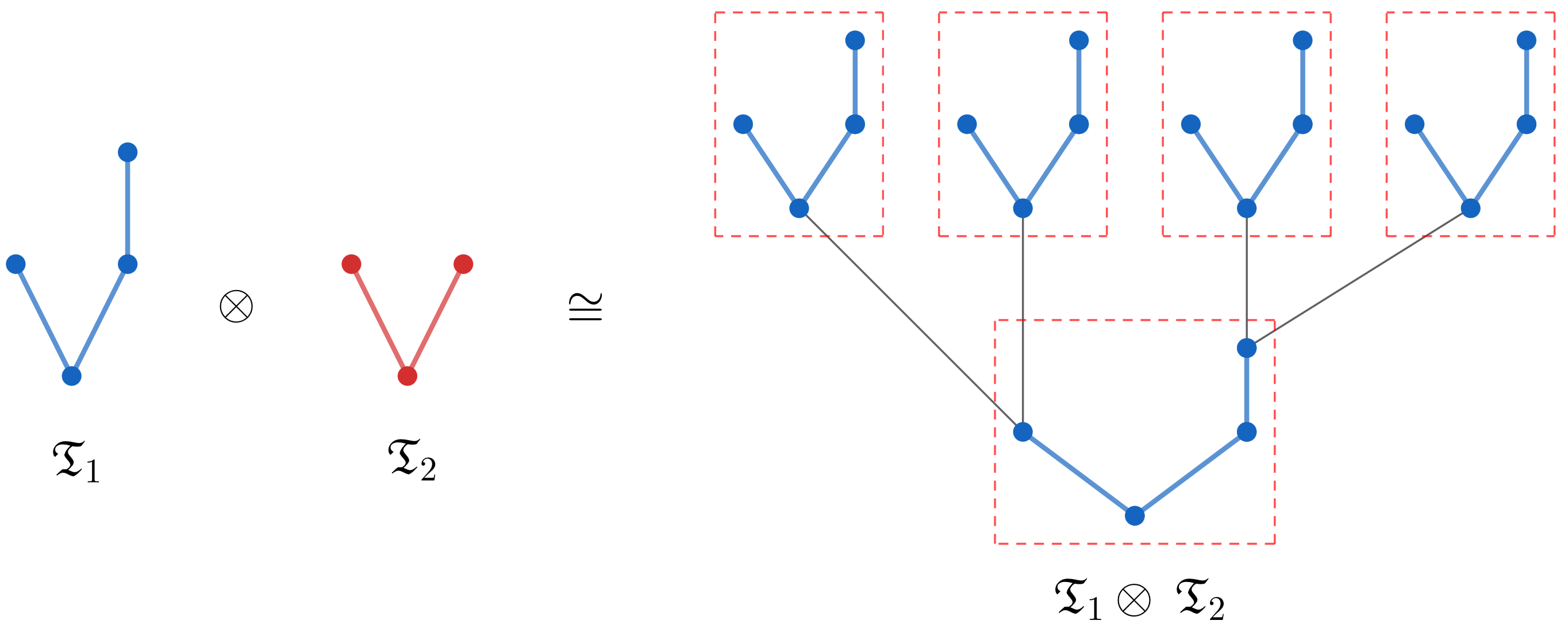}
	\end{center}
	\caption{Examples of path-products of trees (see Definition \ref{def:tree-product}).\label{Fig:Path-Product}}
\end{figure}

\begin{definition}[Path-product of trees] 
\label{def:tree-product}
	Let $\tree_{1} = (T_{1}; <_{1})$ and $\tree_{2} = (T_{2}; <_{2})$ be trees.
	For any $\ndt \in T_{2}$, let 
	\[\mathrm\Phi(\ndt) := \{ f: \tl{T_2}{\ndt} \to \Paths(\tree_{1}) \}\]   
		The \defstyle{path-product \index{path-product!{of trees}} of $\tree_{1}$ with $\tree_{2}$} is defined as the structure 
	 $\tree_{1} \otimes \tree_{2}  =
	\left(T_{1} \otimes T_{2} ; <_{\otimes} \right)$,  
	where:
	\begin{description}
		\item[(i)]
			$T_{1} \otimes T_{2} := 
			\{ (\ndt, f, \nds) \mid \ndt \in T_{2}, f \in \mathrm\Phi(\ndt), \nds \in T_1 \}$,		

		\item[(ii)]
			for any $(\ndt, f, \nds), (\ndu, g, \ndw) \in T_{1} \otimes T_{2}$: 
				$(\ndt, f, \nds) <_{\otimes} (\ndu, g, \ndw)$  \ iff \\  
				(ii.a) $\ndt <_2 \ndu$,  $f = g \rest_{ \tl{\tree_2}{\ndt}}$ and $\nds \in g(\ndt)$ , or \\ 
				(ii.b) $\ndt = \ndu$, $f = g$, and $\nds <_{1} \ndw$.  				
	\end{description}
\end{definition}
Thus, every pair $(\ndt, \nds)$ has distinct representatives in $\tree_{1} \otimes \tree_{2}$, which can be distinguished by the function $f$ appearing in $(\ndt, f, \nds)$. 
Observe also that, if $\tree_2$ has a root $\ndt_0$, then $\Phi(\ndt_0) = \{\emptyset\}$ and $T_{1} \otimes T_{2}$ contains the set $\{ (\ndt_0, \emptyset, \nds) \mid \nds \in T_1  \}.$ 
Two examples of path-products of trees are shown in Figure \ref{Fig:Path-Product}.

\begin{proposition}\label{prop: path-product is forest}
$\tree_{1} \otimes \tree_{2}$ is a forest. 
\end{proposition}

\begin{proof} 
The relation $<_{\otimes}$ is trivially irreflexive. We write $<_{\otimes}^a$ or $<_{\otimes}^b$ when the considered occurrence of $<_{\otimes}$ is determined by clause 
(ii.a) or clause (ii.b) above, respectively. In the proofs that it is transitive and downward-linear, four cases can be considered. We start with transitivity.

\smallskip\noindent
Case 1: $(\ndt, f, \nds) <_{\otimes}^a (\ndu, g, \ndw) <_{\otimes}^a (\ndv, h, z)$. The transitivity of $<_2$ implies $\ndt <_2 \ndv$. Since $f = g \rest_{ \tl{T_2}{\ndt}}$, $g = h \rest_{ \tl{T_2}{\ndu}}$ and $\nds \in g(\ndt)$, we have also $f = h \rest_{ \tl{T_2}{\ndt}}$ and $\nds \in h(\ndt)$, that is, $(\ndt, f, \nds) <_{\otimes}^a  (\ndv, h, z)$.

\smallskip\noindent
Case 2: $(\ndt, f, \nds) <_{\otimes}^b (\ndu, g, \ndw) <_{\otimes}^b (\ndv, h, z)$. The transitivity of $<_1$  implies $(\ndt, f, \nds) <_{\otimes}^b  (\ndv, h, z)$.

\smallskip\noindent
Case 3: $(\ndt, f, \nds) <_{\otimes}^a (\ndu, g, \ndw) <_{\otimes}^b (\ndv, h, z)$.  In this case $\ndt <_2 \ndu = \ndv$ and $g=h$, so that $f = h\rest_{ \tl{T_2}{\ndt}}$ and $\nds \in h(\ndt)$, which implies $(\ndt, f, \nds) <_{\otimes}^a (\ndv, h, z)$.

\smallskip\noindent
Case 4: $(\ndt, f, \nds) <_{\otimes}^b (\ndu, g, \ndw) <_{\otimes}^a (\ndv, h, z)$.  Then $f= g = h\rest_{ \tl{T_2}{\ndt}}$. The first and second inequalities imply $\nds <_1 \ndw$  and $\ndw \in h(\ndt)$, respectively, and hence $\nds \in h(\ndt)$ because $h(\ndt)$ is downward closed. Then we have $(\ndt, f, \nds)  <_{\otimes}^a (\ndv, h, z)$. 

This concludes the proof that $<_{\otimes}$ is transitive. We can consider now the four cases for downward-linearity.

\smallskip\noindent
Case 1:  $(\ndt, f, \nds) <_{\otimes}^a (\ndu, g, \ndw) $ and $ (\ndv, h, z) <_{\otimes}^a (\ndu, g, \ndw)$. The downward-linearity of $<_2$ implies that either $\ndt <_2 \ndv$, or  $\ndv <_2 \ndt$, or  $\ndt = \ndv$. In the first case, since $f = g \rest_{ \tl{T_2}{\ndt}}$ and $h = g \rest_{ \tl{T_2}{\ndv}}$, we have $f = h\rest_{ \tl{T_2}{\ndt}}$. Moreover, since $\nds \in g(\ndt)$, we have also $\nds \in h(\ndt)$, and hence $(\ndt, f, \nds) <_{\otimes}^a (\ndv, h, z)$. The case $\ndv <_2 \ndt$ is symmetric.

Assume now $\ndv = \ndt$. Then, $f \, = \, g \rest_{ \tl{T_2}{\ndt}} \ = \, g\rest_{ \tl{T_2}{\ndv}} \ = \, h$. Since $\nds, z \in g(\ndt) = g(\ndv)$ and $g(\ndt)$ is a path, we have $\nds \leqslant_1 z$ or $z \leqslant_1 \nds$. Hence, $(\ndt, f, \nds) \leqslant_{\otimes}^b  (\ndv, h, z)$ or $(\ndv, h, z) \leqslant_{\otimes}^b (\ndt, f, \nds) $.

\smallskip\noindent
Case 2:  $(\ndt, f, \nds) <_{\otimes}^b (\ndu, g, \ndw) $ and $ (\ndv, h, z) <_{\otimes}^b (\ndu, g, \ndw)$. Since $\ndt = \ndu = \ndv$ and $f=g=h$, the thesis is an immediate consequence of the downward-linearity of $<_1$. 

\smallskip\noindent
Cases 3 (and 4):   $(\ndt, f, \nds) <_{\otimes}^b (\ndu, g, \ndw) $ and $ (\ndv, h, z) <_{\otimes}^a (\ndu, g, \ndw)$ (or vice-versa). The equalities $\ndt = \ndu$ and $f=g$ imply  $\ndv <_2 \ndt$, $h = f \rest_{ \tl{T_2}{\ndv}} $, and $z \in f(\ndv)$, that is, $ (\ndv, h, z) <_{\otimes}^a (\ndt, f, \nds)$.
\end{proof}

\begin{proposition} 
\label{prop:path-products of trees and linear orders}
If  $\tree_1$ is a linear order then 
$\tree_{1} \otimes \tree_{2} \cong 
\tree_{2} \times_{\textrm{lex}} \tree_{1}$.  
\end{proposition}

\begin{proof} 
When  $\tree_1$ is a linear order, it contains a unique path $\pi$. 
So, for any $\ndt$ in $\tree_2$, the set $\Phi(\ndt)$ considered in Definition~\ref{def:tree-product} is the singleton $\{f_t\}$, where $f_t$ is the constant function from $\tl{\tree_2}{\ndt}$ onto $\{T_1\}$. Let $F$ be the constant function from $T_2$ onto $\{T_1\}$. Clearly $f_t \subseteq F$ for every $t$. Then, by Def.~\ref{def:prod_trees_linear_orders}, $\tree_1 \otimes \tree_2$ is isomorphic to $\tree_2 \times_F \{\tree_1\}$, where the mapping $\iota:  (\ndt, f, \nds)  \mapsto (\ndt, \nds)$ defines such an isomorphism.   
By   Proposition \ref{prop:lex-products=trees},  $\tree_1 \otimes \tree_2$ is also isomorphic to $\tree_2 \times_{\rm lex} \tree_1$.
\end{proof}

Thus, the path-product of trees generalises the lexicographic product of trees with linear orders.  
The following result strengthens Proposition \ref{prop:lex-products=trees}.

\begin{proposition} 
\label{prop:path-products=trees}
$\tree_{1} \otimes \tree_{2}$ is a tree if and only if $\tree_2$ is rooted or $\tree_1$ is a linear order. 
\end{proposition}

\begin{proof} 
($\Leftarrow$) Let $(\ndt, f, \nds)$ and $(\ndu, g, \ndw)$ be elements of $\tree_{1} \otimes \tree_{2}$ and assume first that  $\tree_2$ is rooted, with root $\ndt_0$. Three cases can be considered.
\\
Case 1: $\ndt = \ndu =\ndt_0$. Then $f=g= \emptyset$. Since $\tree_1$ is a tree, we can consider a node $z \leqslant_1 \nds, \ndw$. Then, $(\ndt_0, \emptyset, z)<_\otimes (\ndt, f, \nds)$ and $(\ndt_0, \emptyset, z)<_\otimes (\ndu, g, \ndw)$.
\\
Case 2: $\ndt = \ndt_0$ and $ \ndu \not=\ndt_0$ (or vice-versa). Let $\ndw'$ be any element of $g(\ndt_0)$, so that $(\ndt_0, \emptyset, \ndw') <_\otimes (\ndu, g, \ndw)$. We can proceed as in Case~1.
\\
Case 3:  $\ndt \not= \ndt_0$ and $ \ndu \not=\ndt_0$. Consider $\nds' \in f(\ndt_0)$ and $\ndw' \in g(\ndt_0)$ and proceed as above.

The case in which $\tree_1$ is a linear order
 follows from Propositions \ref{prop:path-products of trees and linear orders} and  \ref{prop:lex-products=trees}.

\smallskip
($\Rightarrow$) Assume that $\tree_2$ is not rooted and that $\tree_1$ has at least two different paths. Given any $\ndt \in T_2$, we can consider two functions $f$ and $g$ in $\Phi(\ndt)$  such that $f(\ndu) \neq  g(\ndu)$ for every $\ndu <_2 \ndt$. In particular $f\rest_{T_2^{<\ndv}} \not= g\rest_{T_2^{<\ndv}}$ for every $\ndv <_2 \ndt$. Then, for any $\nds, \ndw \in T_1$, no element of  $T_1 {\otimes} T_2$ is in relation $<_{\otimes}$ with both $(\ndt, f, \nds)$ and $(\ndt, g, \ndw)$.
\end{proof}

The following proposition justifies the intuition about paths in $\tree_1 \otimes \tree_2$ that we have described above.

\begin{proposition}\label{prop: paths in path-products}
(1) Given any path $\patha$ in $\tree_2$ and any function $\varphi: \patha \to \Paths(\tree_1)$, the set 
\begin{equation}\label{eq: paths in products}
\pathpro(\patha, \varphi) := \{(\ndt, f, \nds) \mid \ndt \in \patha, \ f = \varphi\rest_{ \tl{T_2}{\ndt}}\textrm{ and } \nds \in \varphi(\ndt) \}
\end{equation}
is a path in $\tree_1 \otimes \tree_2$, and
\\
(2) every path in $\tree_1 \otimes \tree_2$ is $ \pathpro(\patha, \varphi)$ for some $\patha$ and $\varphi$.
\end{proposition}

\begin{proof} (1)
It is straightforward to check that $ \pathpro(\patha, \varphi)$ is linearly ordered. If $(\ndt, f, \nds) \in  \pathpro(\patha, \varphi)$ and $(\ndu, g, \ndw) <_\otimes (\ndt, f, \nds)$, then either $\ndu <_2 \ndt$ or $\ndu = \ndt$. In the first case we have $\ndu \in \patha$, $g = f\rest_{\tl{T_2}{\ndu}} \ =  \varphi\rest_{\tl{T_2}{\ndu}}$, and $\ndw \in f(\ndu) = \varphi (\ndu)$. Then $(\ndu, g, \ndw) \in  \pathpro(\patha, \varphi)$. If $\ndu = \ndt$, then $g = f =  \varphi\rest_{ \tl{T_2}{\ndt}}$ and $\ndw \in \varphi(\ndu)$ because $\varphi(\ndu)$ is a path. Also in this case we have $(\ndu, g, \ndw) \in  \pathpro(\patha, \varphi)$ and hence we can conclude that this set is downward-closed.

Assume now, for contradiction, that the path $\tilde\pathp$ in $\tree_1 \otimes \tree_2$ contains  $ \pathpro(\patha, \varphi)$ properly and consider any $(\ndu, g, \ndw) \in \tilde\pathp \setminus \pathpro(\patha, \varphi)$. Since $\tilde\pathp$ is linearly ordered, the downward-closedness of $ \pathpro(\patha, \varphi)$ implies $(\ndt, f, \nds) <_\otimes (\ndu, g, \ndw)$ for all $(\ndt, f, \nds) \in  \pathpro(\patha, \varphi)$. In particular we have $\ndt \leqslant \ndu$ for all $\ndt \in \patha$, so that, by the maximality of $\patha$, $\ndu \in \patha$ and $g = \varphi\rest_{T_2^{<\ndu}}$. We have also $\ndw \in \varphi(\ndu)$ because $\varphi(\ndu)$ is a path, and hence a contradiction is obtained. 

\smallskip
(2) Let $\tilde\pathp$ be a path in $\tree_1 \otimes \tree_2$, and consider the set $\patha$ of all $\ndt \in T_2$ such that $(\ndt,f,\nds) \in \tilde\pathp$ for some $f$ and $\nds$. By the linearity of $\tilde\pathp$, for each $\ndt \in \patha$ there exists a unique function $f$ such that $(\ndt,f,\nds) \in \tilde\pathp$ for some $\nds$. We denote this function by $f_\ndt$.

Since $\tilde\pathp$ is a path,  $\patha$ is downward closed and linearly ordered. Moreover, suppose, towards a contradiction, that $\ndt <_2 \ndu$ for all $\ndt \in \patha$. Then we can easily define a node $(\ndu,g,\nds') >_\otimes (\ndt,f_\ndt,\nds)$ for all $(\ndt,f_\ndt,\nds) \in \tilde\pathp$, contradicting the assumption that $\tilde\pathp$ is a path. So, we can conclude that $\patha$ in a path in $\tree_2$.
Using again the fact that $\tilde\pathp$ is a path, we have that, for every $\ndt \in \patha$, the set $\{\nds \mid (\ndt, f_\ndt, \nds) \in \tilde\pathp\}$ is a path in $\tree_1$, which we denote by $\pathp_\ndt$. Furthermore, for all $\ndt' <_2 \ndt$, $\pathp_{\ndt'} = f_\ndt(\ndt')$.

We define the function $\varphi$ by $\varphi(\ndt) := \pathp_\ndt$ for all $\ndt \in \patha$. Then $f_t = \varphi\rest_{T_2^{< \ndt}}$ and hence $\tilde\pathp = \pathpro(\patha, \varphi)$. 
\end{proof}

Note that the definition above readily extends to the case when both $\tree_{1}$ and $\tree_{2}$ are forests.

\medskip\noindent
{\bf Example 1.}
If we allow $\tree_1$ to be a forest, we can consider the particular case in which it consists of two incomparable elements $\nds_0$ and $\nds_1$, so that the only stems in it are the singletons $\{\nds_0\}$ and $\{\nds_1\}$. Assume that $\tree_2$ is $\omega$ and use the natural numbers for the elements of it. For every $n$, the elements of $\Phi(n)$ can be viewed as sequences $(x_0, \dots, x_{n-1})$ of $\nds_0$ and $\nds_1$, where the sequence is empty for $n=0$. Then, for a given $n$ and $f = (x_0, \dots, x_{n-1}) \in \Phi(n)$, $\tree_1 \otimes \tree_2$ contains exactly two elements of the form $(n, f, \nds)$, namely, $(n, f, \nds_0)$ and $(n, f, \nds_1)$. For $n>0$, these two elements are the immediate successors of $(n-1, f', x_{n-1})$, where $f'$ is $(x_0, \dots, x_{n-2})$ for $n>1$ and $\emptyset$ for $n=1$. Now we can observe that $(0,\emptyset, \nds_0)$ and $(0,\emptyset, \nds_1)$ are the two minimal elements of  $\tree_1 \otimes \tree_2$ and are incomparable. We can conclude that $\tree_1 \otimes \tree_2$ is isomorphic to two copies of the binary $\omega$-tree. 
We can also observe that $\tree_2 \otimes \tree_1$ is isomorphic to two disjoint copies of $\omega$. Thus, the product is not commutative (as expected). 

\smallskip\noindent
{\bf Example 2.}
If we want $\tree_1$ to be a tree, we can let it be a three-element tree: $\nds_0 >_1 \nds<_1 \nds_1$. Then the paths in $\tree_1$ are the sets $\overline{\nds}_0 = \{ \nds, \nds_0\}$ and $\overline{\nds}_1 =\{ \nds, \nds_1\}$.  For $\tree_2$ as above, the elements of $\Phi(n)$ can be viewed as (possibly empty) sequences $(\overline{x}_0, \dots, \overline{x}_{n-1})$, where each $\overline{x}_i$ is $\overline{\nds}_0$ or $\overline{\nds}_1$. For a given $f \in \Phi(n)$, $(n, f, \nds_0)$ and $(n, f, \nds_1)$ are (incomparable) immediate successors of $(n, f, \nds)$. Moreover, if $f'= (\overline{x}_0, \dots, \overline{x}_{n-2})$ and $\overline{x}_{n-1} = \overline{\nds}_i$, then $(n, f, \nds)$ is the only immediate successor of $(n-1, f', \nds_i)$ and hence $\{(n-1, f', \nds_i), (n, f, \nds) \}$ is a maximal bridge in $\tree_1 \otimes \tree_2$. We can observe now that, for every $(n, f, \ndw)$, we have $(0, \emptyset, \nds) \leq_\otimes (n, f, \ndw)$. Thus,  $\tree_1 \otimes \tree_2$ is a rooted tree in which every element has either one or two immediate successors. This implies that the condensation of  $\tree_1 \otimes \tree_2$ is isomorphic to the binary $\omega$-tree.

\begin{proposition}
\label{prop:products}
The path-products of trees $\tree_1 \otimes \tree_2$, where  $\tree_2$ is not a singleton,  preserve the following properties assumed to hold in both factors: 
\begin{enumerate}
\item finiteness; 
\item density;
\item well-foundedness; 
\item upward discreteness, if and only if $\tree_1$ is leafless or rooted;
\item downward discreteness,  if and only if $\tree_1$ has no root or every path in it has a leaf;
\item Dedekind completeness, if $\tree_1$ has a root and every path in $\tree_1$ has a leaf.
\end{enumerate}

In the case when  $\tree_2$ is a singleton, $\tree_1 \otimes \tree_2 \cong \tree_1$, so all properties are trivially preserved.  

\end{proposition}

\begin{proof}
1, 2. The preservation of finiteness is trivial.  As for density, assume $(\ndt, f, \nds) <_{\otimes} (\ndu, g, \ndw)$. If $\nds$ and $\ndw$ are respectively a leaf of $\tree_1$ and  the root of $\tree_1$, if the latter exists, then the existence of a node strictly between $(\ndt, f, \nds)$ and $ (\ndu, g, \ndw)$ follows from the density of $\tree_2$. In all other cases we can appeal to the density of $\tree_1$. 

\smallskip\noindent
3. 
We prove the thesis by showing that  every path $\tilde\patha$  in $\tree_1 \otimes \tree_2$  is well-ordered.
Let $X$ be a non-empty subset of $\tilde\patha$ and consider the set $Y$ of all nodes $\ndt$ such that $(\ndt, f, \nds) \in  X$ for some $f$ and $\nds$. Since $X$ is linearly ordered in $\tree_1 \otimes \tree_2$, Definition~\ref{def:tree-product} implies that $Y$ is linearly ordered in $\tree_2$. Then,  $Y$ has a minimum $\ndt_0$ because $\tree_2$ is well-founded. Using the definition of $<_\otimes$ and the linearity of $X$ again, we have that there is only one function $f_0$ such that $(t_0, f_0, \nds) \in X$ for some $\nds \in T_1$, and that $f_0 = f\rest_{ \tl{T_2}{\ndt_0}}$ for all $(\ndt, f, \ndw) \in X$. 
Consider now the set $Z = \{\nds \mid (t_0, f_0, \nds) \in X \}$ and let $\nds_0$ be its minimum, which exists because $\tree_1$ is well-founded. We can conclude that $(\ndt_0, f_0, \nds_0)$ is the minimum of $X$.

\smallskip\noindent
4. Consider a node $(\ndt,f,\nds)$ in $\tree_1 \otimes \tree_2$ and let $\pathpro(\patha, \varphi)$, as defined in~(\ref{eq: paths in products}), be a path containing it. Then, $\patha$ is a path in $\tree_2$, $\varphi$ is a function from $\patha$ into $\Paths(\tree_1)$, 
$ \ndt \in \patha, \ f = \varphi\rest_{ \tl{T_2}{\ndt}}$ and $\nds \in \varphi(\ndt) $. 
If $\tree_1$ is leafless, the node $\nds$ has an immediate successor $\nds^+$ in $\varphi(\ndt)$ and $(\ndt,f,\nds^+)$ is the immediate successor of $(\ndt,f,\nds)$ in $\pathpro(\patha, \varphi)$. 

If   $\nds$ is a leaf in $\tree_1$,  we can use the upward discreteness of $\tree_2$ and consider the immediate successor $\ndt^+$ of $\ndt$ in $\patha$. Let $ f^+$ be $\varphi\rest_{ \tl{T_2}{\ndt^+}}$.  If $\tree_1$ is rooted with root $\ndr$, then $\ndr$ is also the first element of $\varphi(t^+)$ and hence $(\ndt^+,f^+,\ndr)$ is the immediate successor of $(\ndt,f,\nds)$ in $\pathpro(\patha, \varphi)$. 

Assume now that $\tree_1$  has a leaf $\nds$ and no root. Consider an element of the product of the form $(\ndt,f,\nds)$ and a node $(\ndu,g,\ndv) >_\otimes (\ndt,f,\nds)$. Since $\tree_1$ has no root, there exists a node $\ndv' <_1 \ndv$. It follows that $(\ndt,f,\nds) <_\otimes (\ndu,g,\ndv') <_\otimes (\ndu,g,\ndv)$.

\smallskip\noindent
5. The proof in this case is similar to the one above and simpler.

\smallskip\noindent
6.  Assume that $\tree_1$ is rooted at $\ndr$, and that every path in it has a leaf. Write $l(\pathp)$ for the leaf of the path $\pathp$. Let $X$ be a non-empty, bounded-below set of nodes in $\tree_1 \otimes \tree_2$. This implies that $X$ is contained in a component of $\tree_1 \otimes \tree_2$.
We have to show that
\[
  \mathrm{LB}(X):=\{y\in T_1\otimes T_2 : y\leq_\otimes x\text{ for every }x\in X\}
\]
has a greatest element.

Choose \(x_0=(t_0,f_0,s_0)\in X\), and choose a path of \( \tree_1\otimes  \tree_2\) containing \(x_0\). By Proposition~\ref{prop: paths in path-products}, this path has the form
\[
  \pathpro(\patha,\varphi)=\{(t,\varphi\rest_{T_2^{<t}},s):t\in \patha,\ s\in\varphi(t)\},
\]
where \( \patha\) is a path in \( \tree_2\) and \(\varphi:  \patha\to\Paths(T_1)\). Since paths are downward closed, every lower bound of \(X\) belongs to \(\pathpro( \patha,\varphi)\).

Let
\[
  C:=\{t\in  \patha:\text{ for some }s\in\varphi(t),
  (t,\varphi\rest_{T_2^{<t}},s)\in \mathrm{LB}(X)\}.
\]
The set \(C\) is a non-empty initial segment of \( \patha\), bounded above by \(t_0\). Then, by Dedekind completeness of $\tree_2$, $C$ has a supremum $\ndt^*$ in $\patha$.  We  show that \(\ndt^* \in C\), which implies that $\ndt^*$ is the greatest element of $C$.

Suppose $\ndt^* \not\in C$. Then, for every \(\ndv<_2\ndt^*\), some \(\ndt\in C\) satisfies \(\ndv <_2 \ndt<_2\ndt^*\). It follows from Definition~\ref{def:tree-product} that every \(x=(u,g,w)\in X\) satisfies \(\ndt^*\leqslant_2\ndu\), and that \(g \rest_{T_2^{<\ndt^*}}=\varphi \rest_{T_2^{<\ndt^*}}\). This implies 
\(
  (\ndt^*,\varphi \rest_{T_2^{<\ndt^*}},\ndr) \in \mathrm{LB}(X)
\), and hence \(\ndt^*\in C\). 

Set  \(h:=\varphi \rest_{T_2^{<\ndt^*}}\).
and consider the set
\[
  S:=\{s\in T_1:(\ndt^*,h,s)\in \mathrm{LB}(X)\}.
\]
This set is non-empty. For each \(x=(u,g,w)\in X\), define
\[
  \lambda_x :=
  \begin{cases}
    w, & \text{if } \ndt^*= u,\\
     l(g(\ndt^*)), & \text{if }\ndt^*<u,
  \end{cases}
\]
The set
\(
  Z:=\{\lambda_x:x\in X\}
\)
is a non-empty subset of $T_1$ and is bounded below by \(r\). Since \(\tree_1\) is Dedekind complete, \(Z\) has an infimum \(s^*\) in \(T_1\). 
We claim that
\(
  (\ndt^*,h,s^*)=\inf(X).
\)

First, \((\ndt^*,h,s^*)\) is a lower bound of \(X\). Assume  $x \in X$. If \(x=(\ndt^*,h,\ndw)\), then \(s^*\leqslant_1 \ndw\). If \(x=(\ndu,g,w)\) with \(\ndt^*<\ndu\), then \(s^*\leqslant_1  l(g(\ndt^*))\), so \(s^*\in g(\ndt^*)\), and therefore
\(
  (\ndt^*,h,s^*)<_\otimes x
\).

Second, \((\ndt^*,h,s^*)\) is the greatest lower bound. Let \(y=(\ndt,g,\ndv)\in \mathrm{LB}(X)\). Since \(y\in \pathpro(\patha,\varphi)\), either \(t<_2\ndt^*\) or \(t=\ndt^*\). The case \(\ndt^*<_2 t\) is impossible by maximality of \(\ndt^*\). If \(t<_2\ndt^*\), then \(y<_\otimes(\ndt^*,h,s^*)\). If \(t=\ndt^*\), then \(g=h\), and \(\ndv\) is a lower bound in \(\tree_1\) of every element of \(Z\). Since \(s^*=\inf_{\tree_1}(Z)\), we get \(\ndv\leqslant_1 s^*\), whence
\(
  y\leqslant_\otimes(\ndt^*,h,s^*).
\)
Thus every lower bound of \(X\) is below \((\ndt^*,h,s^*)\), and \((\ndt^*,h,s^*)\) is itself a lower bound of \(X\). Hence it is \(\inf(X)\).
\end{proof}

Note that the conditions in Claim~6 of Proposition \ref{prop:products}
are sufficient but not necessary. Counterexamples to the \lq\lq{\it only if}'' direction of Claim~6 
are the following. Assume that $\tree_2$ consists of two nodes, $\ndt_1 <_2 \ndt_2$. Let $\tree_1$ be the set $\omega$ of natural numbers. Then $\tree_1 \otimes \tree_2 \cong \omega + \omega$, which is Dedekind complete, even though $\tree_1$ has  no leaf. If instead $\tree_1$ is the set $\omega^*$ of nonpositive integers with the usual order, then $\tree_1 \otimes \tree_2$ is isomorphic to $\omega^* + \omega^*$, which is Dedekind complete, even though $\tree_1$ has  no root.

\subsection{Bridges and condensations of path-products of trees}
\label{subsec:path-products-trees-Bridges and condensations} 

\begin{lemma}\label{lem:bridges_in_p_product}
Assume that $\pathb$ is a segment in $\tree_1$,  $\ndt$ is a node in $\tree_2$, and $f \in\mathrm{\Phi}(\ndt)$. Then, (1) $\pathb$ is a bridge if and only if $\tilde\pathb = \{(\ndt, f, \nds) \mid \nds \in \pathb\}$ is a bridge in $\tree_1 \otimes \tree_2$, (2) if $\tree_1$ has no singular path, then $\pathb$ is maximal if and only if 
$\tilde\pathb$ is maximal.
\end{lemma}

\begin{proof} (1 $\Rightarrow$)
Assume that $\pathb$ is a bridge and consider a path $\tilde\pathp$   in $\tree_1 \otimes \tree_2$ such that $\tilde\pathp \cap \tilde\pathb$ is nonempty. Let $(\ndt, f, \ndw)$ be any element of $\tilde\pathp \cap \tilde\pathb$.  By Prop.~\ref{prop: paths in path-products}, we can assume $\tilde\pathp =  \pathpro(\patha, \varphi)$, for a path $\patha$ in $\tree_2$ and function $\varphi$ from $\patha$ into $\Paths(\tree_1)$. Then, by (\ref{eq: paths in products}), $\ndt \in \patha$, $f = \varphi\rest_{ \tl{T_2}{\ndt}}$, and $\ndw \in \varphi(\ndt)$. We have also $\pathb \subseteq \varphi(\ndt)$ because $\ndw \in \pathb$ and $\pathb$ is a bridge. Hence $(\ndt, f, \nds) \in \tilde\pathp$ for every $\nds \in \pathb$, which proves that $\tilde\pathb$ is a bridge.

(1 $\Leftarrow$) Assume that $\pathb$ is a furcation and consider a path $\pathq$ in $\tree_1$ such that $\pathq \cap \pathb \not= \emptyset$ and $\pathb \not\subseteq \pathq$. Let $\nds$ and $\ndw$ be elements of $\pathq \cap \pathb$ and $\pathb \setminus \pathq$, respectively. Let $\tilde\pathp =  \pathpro(\patha, \varphi)$ be any path in $\tree_1 \otimes \tree_2$ such that $\ndt \in \patha$, $f \subseteq \varphi$, and $\varphi(t) = \pathq$. Then $\tilde\pathp \cap \tilde\pathb \not= \emptyset$ because $(\ndt, f, \nds) \in \tilde\pathp$. But $(\ndt, f, \ndw) \not\in \tilde\pathp$ because $\ndw \not\in \pathq = \varphi(t)$. We can conclude that $\tilde\pathb \not\subseteq \tilde\pathp$ and hence $\tilde\pathb$ is a furcation.

\smallskip
(2)  We first show that  all the elements $(\ndt, f, \nds)$ of a bridge in $\tree_1 \otimes \tree_2$ have the same $\ndt$ and $f$. Consider a segment $\tilde\patha$ in $\tree_1 \otimes \tree_2$ and let  $(\ndt_0, f_0, \nds)$ be an element of it. Let $\tilde X$ denote the set of all elements of $\tilde\patha$ of the form $(\ndt_0, f_0, \ndv)$ and let $X$ be $\{\ndv \mid (\ndt_0, f_0, \ndv) \in \tilde X\}$. Assume now that $\tilde\patha$ contains an element $(\ndt, f, \ndw)$ with $\ndt_0 <_2 \ndt$. Then $X \subseteq f(\ndt_0)$ and, by the convexity of $\tilde\patha$,  $X$ is a branch in $\tree_1$. Since $\tree_1$ has no singular path implies that $X$ is a  furcation in $\tree_1$, therefore, by part~(1), $\tilde X$ is a furcation in $\tree_1 \otimes \tree_2$. Consequently, $\tilde\patha$ is not a bridge.

($\Rightarrow$)
Assume now that $\pathb$ is maximal and consider a bridge  $\tilde\pathb' \supseteq\tilde\pathb$. As observed above, all the elements of $\tilde\pathb'$ have the form $(\ndt, f, \nds)$, for fixed $\ndt$ and $f$. 
By part~(1), the set  $\pathb' = \{\nds \mid (\ndt, f, \nds) \in \tilde\pathb'\}$ is a bridge. We have also $\pathb \subseteq \pathb'$ and hence, by the maximality of $\pathb$, $\pathb = \pathb'$, which implies $\tilde\pathb = \tilde\pathb'$.

($\Leftarrow$) This implication can be proved in essentially the same way as the converse one.
\end{proof}

\begin{proposition}\label{prop:condensation_of_path_products}
If $\tree_1$ has no singular path, then $\bridge{\tree_1 \otimes \tree_2}$ is isomorphic to $\bridge{\tree_1} \otimes \ \tree_2$.
\end{proposition}

\begin{proof}\label{eq:stems_in_product}
For every $\ndt \in T_2$ and every $f \in \mathrm\Phi(\ndt)$, let $\bridge{f}$ be the function from $\tl{T_2}{\ndt}$ into $\mathcal{P}(\bridge{T_1})$ defined by
$\bridge{f}(\ndu)=\bridge{f(\ndu)}$.
Since $f(\ndu)$ is a path in $\tree_1$, Proposition~4.12 of \cite{GorankoKellermanZanardo2022a} and the subsequent observations imply that $\bridge{f(\ndu)}$ is a path in $\bridge{\tree_1}$. Moreover, the same proposition implies that every path in $\bridge{\tree_1}$ is of the form $\bridge{\pathp}$ for some path $\pathp$ in $\tree_1$. 
Then,  $\bridge{\tree_1} \otimes \ \tree_2$ consists of all triples of the form $(\ndt, \bridge{f}, \bridge{\nds})$, where $\nds \in T_1$.

It follows from the proof of Part~(2) of Lemma~\ref{lem:bridges_in_p_product} that the only maximal bridges in $\tree_1 \otimes \tree_2$ are sets of the form $\bridge{(\ndt, f, \nds) }=\{(\ndt, f, \ndu) \in \tree_1 \otimes \tree_2 \mid \ndu \in \bridge{\nds} \}$. Define the map $\psi$ from $\bridge{\tree_1 \otimes \tree_2}$ to $\bridge{\tree_1} \otimes \ \tree_2$ by $\psi(\bridge{(\ndt, f, \nds) }) := (\ndt, \bridge{f}, \bridge{\nds})$. The above observations about the structure of $\bridge{\tree_1} \otimes \ \tree_2$ show that $\psi$ is surjective and that $\bridge{f}$ maps each element of $T_2$ to a path in $\bridge{\tree_1}$. We also have  that, for all $f,g \in \bigcup_{\ndt \in T_2} \mathrm\Phi(\ndt)$, $f \subseteq g$ implies $\bridge{f} \subseteq \bridge{g}$. Moreover, in any tree, if $\bridge{\ndv}$ and $\bridge{\ndw}$ are distinct bridges, then $\ndv < \ndw$ iff $\bridge{\ndv} < \bridge{\ndw}$. Hence, the function $\psi$ is order preserving and   it is an order isomorphism.
\end{proof}

\subsection{Branching in path-products of trees}
\label{subsec:path-products-trees-Branching} 

In order to investigate the 
branching structure of $\tree_1 \otimes \tree_2$, we first characterize the stems in this set. Consider a stem $\stemr$ in $\tree_2$ and a function $\varphi: \stemr \to \Paths(\tree_1)$. We set
\begin{equation}\label{eq: stems in products_1}
\tilde\stemr_\varphi := \{(\ndt, f, \nds) \mid \ndt \in \stemr, \ f = \varphi\rest_{ \tl{T_2}{\ndt}}\textrm{ and } \nds \in \varphi(\ndt) \}.
\end{equation}
The proof of Proposition~\ref{prop: paths in path-products} shows that $\tilde\stemr_\varphi$ is a stem in $\tree_1 \otimes \tree_2$.

\smallskip
Given a stem  $\stem$ in $\tree_1$, $\ndt \in T_2$, and $f \in \mathrm{\Phi}(t)$, we set  
\begin{equation}\label{eq: stems in products_2}
\tilde\stem_{\ndt, f} := \{(\ndu,g, \nds) \in  T_1 \otimes T_2 \mid (\ndu,g, \nds) \leqslant_\otimes (\ndt, f, \ndw)\text{ for some } \ndw \in \stem  \}.
\end{equation} 
Observe that 
\begin{equation}\label{eq: stems in products_3}
\tilde\stem_{\ndt, f} \ := \ \{(\ndu,f \rest_{\tl{T_2}{\ndu}}, \nds)  \mid \ndu <_2 \ndt \text{ and } 
\nds \in f(\ndu) \} 
\ \cup \ \{ (\ndt, f, \ndw) \mid \ndw \in \stem  \}.
\end{equation} 
The sets $\tilde\stem_{\ndt, f}$ are linear and downward-closed. Since $\stem$ is a stem, they are stems in $\tree_1 \otimes \tree_2$.

\begin{proposition}\label{prop:stems_in_product}
Every stem in $\tree_1 \otimes \tree_2$ has one of the forms described in (\ref{eq: stems in products_1}) or (\ref{eq: stems in products_2}) above. That is, 
\\
(a) $\tilde\stemr_\varphi$ for a stem $\stemr$ in $\tree_2$, or 
\\
(b)
 $\tilde\stem_{\ndt, f}$ for a stem $\stem$ in $\tree_1$.
\end{proposition}

\begin{proof}
Let $\tilde\stem$ be a stem in $\tree_1 \otimes \tree_2$. If $\tilde\stem$ is a path, apply Proposition~\ref{prop: paths in path-products}, so it is of the form (\ref{eq: stems in products_1}). Then assume for the rest of the proof that $\tilde\stem$ is a proper stem.

Set $\pathb : = \{  \ndu  \mid (\ndu, f , \nds) \in \tilde\stem \text{ for some } f \text{ and } \nds \}$. Since $\tilde\stem$ is downward-closed, $\pathb$ is downward-closed too. Then $\pathb$ is a stem  in $\tree_2$. Three cases can be considered.

\smallskip
\noindent
Case 1: $\pathb$ is a stem with no last element. Set $F := \{g : (\ndu,g, \ndw) \in \tilde\stem \text{ for some } \ndu \in T_2 \text{ and }\ndw \in T_1 \}$. By Definition~\ref{def:tree-product}, the inclusion relation linearly orders $F$, and hence the union $\varphi$ of all functions in $F$ is a function.  We show that $\tilde\stem$ is the stem $\tilde\pathb_\varphi$ defined in (\ref{eq: stems in products_1}). Given any $(\ndt, f, \nds) \in \tilde\stem$, there exists an element $(\ndu,g, \ndw)$ of $ \tilde\stem$ such that $\ndt <_2 \ndu$, which implies $(\ndt, f, \nds) <_\otimes (\ndu,g, \ndw)$. Then, since $\tilde\stem$ is downward-closed, $(\ndt, f, \nds') \in \tilde\stem$ for every $\nds' \in g(\ndt) = \varphi(\ndt)$.

\smallskip
\noindent
Case 2: $\pathb$ is a proper stem with  last element $\ndt$.  Consider the set $\{\nds \mid (\ndt, f, \nds) \in \tilde\stem \}$, which is  either a proper stem $\stem$ or a path $\pathq$ in $\tree_1$. Then, respectively, $\tilde\stem$ is $\tilde\stem_{\ndt, f}$ or $\tilde\pathb_\varphi$, where $\varphi$ agrees with $f$ on $\tl{T_2}{\ndt}$ and $\varphi(\ndt) = \pathq$.

\smallskip
\noindent
Case 3: $\pathb$ is a path. $\pathb$ must have a last element $\ndt$. Otherwise, we can use the proof of Case~1 to conclude that $\tilde\stem$ is a path too. Then, the set $\stem := \{ \nds \mid (\ndt, f, \nds) \in \tilde\stem  \}$ is a stem and $\tilde\stem = \tilde\stem_{\ndt, f}$.
\end{proof}

\begin{proposition}\label{prop:branching_in_products_1}
Assume that $\tree_1$ has at least two paths and that $\stemr$ is a proper stem in $\tree_2$. Let $\tilde\stemr_\varphi$ be defined as in (\ref{eq: stems in products_1}). Then $\tree_1 \otimes \tree_2$ is branching$_1$ at $\tilde\stemr_\varphi$ if and only if $\tg{\tree_2}{\stemr}$ has no minimum node.
\end{proposition}

\begin{proof}
Assume that $\tg{\tree_2}{\stemr}$ has a minimum node $\ndt$ and let $\tilde\patha = \pathpro(\patha, \varphi_\patha)$ and $\tilde\pathb = \pathpro(\pathb, \varphi_\pathb)$ be any two paths containing $\tilde\stemr_\varphi$. The paths $\varphi_\patha(\ndt)$ and $\varphi_\pathb(\ndt)$ in $\tree_1$  have non-empty intersection because $\tree_1$ is a tree. Let $\nds$ be any element of $\varphi_\patha(\ndt) \cap \varphi_\pathb(\ndt)$. Consider the node $(\ndt, f, \nds)$, where $f=\varphi$, which is an element of $\mathrm\Phi(t)$. Then $(\ndt, f, \nds) \in \tilde\patha \cap \tilde\pathb$ and $(\ndu, g, \ndw) <_\otimes (\ndt, f, \nds)$ for every $(\ndu, g, \ndw) \in \tilde\stemr_\varphi$, and hence $\tilde\patha$ and $\tilde\pathb$ are undivided at $\tilde\stemr_\varphi$.

\smallskip
Assume now that $\tg{\tree_2}{\stemr}$ has no minimum. Consider two paths $\patha$ and $\pathb$ containing $\stemr$ in $\tree_2$. Set $\tilde\patha := \pathpro(\patha, \varphi_\patha)$ and $\tilde\pathb := \pathpro(\pathb, \varphi_\pathb)$, where $\varphi_\patha$ and $\varphi_\pathb$ are extensions of $\varphi$. Then $\tilde\stemr_\varphi \subseteq \tilde\patha \cap \tilde\pathb$. Two cases can be considered.
\\
Case 1: $\patha \cap \pathb = \stemr$. Assume $(\ndt, f, \nds) \in \tilde\patha \cap \tilde\pathb$. Then $\ndt \in \patha \cap \pathb = \stemr$, 
$f = \varphi\rest_{ \tl{T_2}{\ndt}}$, and $\nds \in \varphi(\ndt)$. By (\ref{eq: stems in products_1}), we have $(\ndt, f, \nds) \in \tilde\stemr_\varphi$. We can conclude that $\tilde\patha \cap \tilde\pathb = \tilde\stemr_\varphi$, so that  $\tree_1\otimes\tree_2$ is branching$_1$ at $\tilde\stemr_\varphi$. 
\\
Case 2: $\patha \cap \pathb \supsetneq \stemr$. Then $\mathsf X := \patha \cap \pathb \cap \tg{T_2}{\stemr} \neq \emptyset$. The assumption on $\tg{\tree_2}{\stemr}$ implies that $\mathsf X$ has no minimum; otherwise, since $\patha$ and $\pathb$ are downward-closed, the minimum of $X$ would also be the minimum of  $\tg{T_2}{\stemr}$. Since $\tree_1$ has more than one path, we can also assume that $\varphi_\patha$ and $\varphi_\pathb$ satisfy the condition $\varphi_\patha(\ndu) \neq\varphi_\pathb(\ndu)$ for all $\ndu$ in $\mathsf X$. Consider any $(\ndt, f, \nds) \in 
\tilde\patha \cap \tilde\pathb$, so that $\ndt \in \patha \cap \pathb$ and $f = \varphi_\patha{ \tl{T_2}{\ndt}} \ = \varphi_\pathb\rest_{ \tl{T_2}{\ndt}}$. We have $\ndt \in \stemr$ because, otherwise, $\mathsf X$ would contain a node $\ndu <_2 \ndt$ and hence the equality $\varphi_\patha\rest_{ \tl{T_2}{\ndt}} \ = \varphi_\pathb\rest_{ \tl{T_2}{\ndt}}$ would not hold.
Then $f = \varphi\rest_{ \tl{T_2}{\ndt}}$ and hence $(\ndt, f, \nds) \in \tilde\stemr_\varphi$. We can conclude that $\tree_1 \otimes \tree_2$ is branching$_1$ at $\tilde\stemr_\varphi$.
\end{proof}

The proof of Case 1 above shows that $\tree_1 \otimes \tree_2$ is branching$_1$ at $\tilde\stemr_\varphi$ whenever $\tree_2$ is branching$_1$ at $\stemr$, regardless of how many paths $\tree_1$ has. Observe also that, if $\tree_2$ is branching$_1$  at $\stemr$, then $\tg{\tree_2}{\stemr}$ has no minimum. 

If instead $\tree_2$ is not branching$_1$ at $\stemr$, then the assumption $\patha \cap \pathb \supsetneq \stemr$ of Case~2 holds for any two paths $\patha$ and $\pathb$. We show that the assumption that $\tree_1$ has at least two paths is necessary in this case. Consider the paths $\tilde\patha := \pathpro(\patha, \varphi_\patha)$ and $\tilde\pathb := \pathpro(\pathb, \varphi_\pathb)$, where $\varphi_\patha$ and $\varphi_\pathb$ are extensions of $\varphi$. By Proposition~\ref{prop: paths in path-products}, $\tilde\patha$ and $\tilde\pathb$ can be viewed as arbitrary paths containing $\tilde\stemr_\varphi$. Assume that $\tree_1$ has only one path $\pathp$ (which coincides with $\tree_1$). Then $\varphi$, $\varphi_\patha$,  and $\varphi_\pathb$ are constant functions taking always the value $\pathp$. Consider any $\ndt \in (\patha \cap \pathb) \setminus \stemr$, let $f$ be the only element of $\Phi(\ndt)$ and let $\nds$ be an element of $\pathp$. Then $(\ndt, f, \nds) \in \tilde\patha \cap \tilde\pathb$ and $(\ndu, g, \ndw) <_\otimes (\ndt, f, \nds)$ for all $(\ndu, g, \ndw)  \in \tilde\stemr_\varphi$, which means that $\tilde\patha$ and $\tilde\pathb$ are undivided at $\tilde\stemr_\varphi$.

\begin{proposition}\label{prop:branching_in_products_2}
If the tree   $\tree_2$ is branching$_2$ at the stem $\stemr$, then $\tree_1 \otimes \tree_2$ is branching$_2$ at the stem $\tilde\stemr_\varphi$  defined as in (\ref{eq: stems in products_1}).
\end{proposition}

\begin{proof}
Assume that $\tree_2$ is branching$_2$ at $\stemr$ and consider any $(\ndt, f, \nds) >_\otimes \tilde\stemr_\varphi$. Then $\ndt >_2 \stemr$ and hence there exists $\ndu >_2 \stemr$ such that $\ndt \not\smile_2 \ndu$. Choose, respectively, a (not necessarily proper) extension $g$ of $\varphi$ in $\mathrm\Phi(\ndu)$  and a node $\ndw$ in $T_1$. Then $(\ndu, g, \ndw) >_\otimes \tilde\stemr_\varphi$ and $(\ndu, g, \ndw) \not\smile_\otimes (\ndt, f, \nds)$, which concludes the proof.
\end{proof}

The converse of this proposition does not hold. To provide a counterexample, consider a tree $\tree_1$ such that, for any $\nds$ in it, there exists  $\ndw$ such that $\ndw \not\smile_1 \nds$. Assume now that $\tg{\tree_2}{\stemr}$ has a minimum $\ndt$, so that $\tree_2$ is not branching$_2$ at $\stemr$. Let  $(\ndu, f, \ndv)$ be a node  in $\tg{(\tree_1\otimes\tree_2)}{\tilde\stemr_\varphi}$ and let $g$ be $f_{<\ndt}$, so that $g$ agrees with $\varphi$ on $\stemr$ and $g \in  \mathrm\Phi(\ndt)$.   If $\ndt = \ndu$, and hence $f=g$, we  consider a $\ndw \in T_1$ such that $\ndw \not\smile_1 \ndv$. From this follows $(\ndt, g, \ndw) \not\smile_\otimes (\ndt, f, \ndv)$.  If $\ndt <_2 \ndu$, we consider two nodes $(t,g, \nds)$ and $(t,g, \ndw)$ with $\nds \in f(\ndt)$ and $\ndw \not\in f(\ndt)$. Then $(\ndt, g, \ndw) \not\smile_\otimes(t,g, \nds) <_\otimes (\ndu, f, \ndv)$, whic implies $(\ndt, g, \ndw) \not\smile_\otimes (\ndu, f, \ndv)$.

\begin{proposition}\label{prop:branching_in_products_3}
For every proper stem $\stem$ in $\tree_1$ and every proper stem of the form $\tilde\stem_{\ndt,f}$ in $\tree_1 \otimes \tree_2$,   $\tree_1$ is branching$_1$ (resp. branching$_2$) at $\stem$ if and only if $\tree_1 \otimes \tree_2$ is branching$_1$ (resp. branching$_2$) at $\tilde\stem_{\ndt,f}$.
\end{proposition}

\begin{proof}
Consider first the branching$_1$ property. Assume that $\tree_1$ is branching$_1$ at $\stem$ and let $\pathp$ and $\pathq$ be paths in $\tree_1$ such that $\pathp \cap \pathq =\stem$. Let $\patha$ be a path passing through $\ndt$  in $\tree_2$ and let $\varphi_\pathp$ and $\varphi_\pathq$ be functions from $\patha$ into $\Paths(\tree_1)$ such that $\varphi_\pathp(\ndu) =\varphi_\pathq(\ndu) = f(\ndu)$ for all $\ndu <_2 \ndt$, $\varphi_\pathp(\ndt) = \pathp$, and $\varphi_\pathq(\ndt) = \pathq$. 
Set $\tilde\pathp := \pathpro(\patha, \varphi_\pathp)$ and $\tilde\pathq := \pathpro(\patha, \varphi_\pathq)$. We show that $\tilde\pathp \cap \tilde\pathq =\tilde\stem_{\ndt,f}$, so that $\tree_1 \otimes \tree_2$ is branching$_1$ at $\tilde\stem_{\ndt,f}$. Given any $(\ndu, g, \ndw) \in \tilde\pathp \cap \tilde\pathq$, observe first that $\ndu \leqslant_2 \ndt$ because $ g = \varphi_\pathp\!\!\restriction_{ \tl{T_2}{\ndu}} \ = \varphi_\pathq\!\!\restriction_{ \tl{T_2}{\ndu}}$ and $\varphi_\pathp(\ndt) \neq \varphi_\pathq(\ndt)$. If $\ndu <_2 \ndt$, then $g \subseteq f$ and hence $(\ndu, g, \ndw) \in \tilde\stem_{\ndt,f}$. The only remaining possibility is $\ndu = \ndt$, which implies $g=f$. We have that $(\ndt, f, \ndw) \in \tilde\pathp \cap \tilde\pathq$ iff $\ndw \in \varphi_\pathp(\ndt) \cap  \varphi_\pathq(\ndt) = \pathp \cap \pathq = \stem $. By~(\ref{eq: stems in products_3}) this concludes the proof.

Assume now  that $\tree_1 \otimes \tree_2$ is branching$_1$ at $\tilde\stem_{\ndt,f}$. Let $\tilde\patha = \pathpro(\patha, \varphi_\patha)$ and $\tilde\pathb = \pathpro(\pathb, \varphi_\pathb)$ be paths in $\tree_1 \otimes \tree_2$ such that  $\tilde\patha \cap \tilde\pathb = \tilde\stem_{\ndt,f}$. By (\ref{eq: stems in products_2}), we have that $\varphi_\patha$ and $\varphi_\pathb$ agree with $f$ on $\tl{T_2}{\ndt}$ and $\ndt \in \patha \cap \pathb$. Let $\pathp$ and $\pathq$ be the paths $\varphi_\patha(\ndt)$ and $\varphi_\pathb(\ndt)$. The equality $\tilde\patha \cap \tilde\pathb = \tilde\stem_{\ndt,f}$ implies $\pathp \cap \pathq = \stem$, and hence $\tree_1$ is branching$_1$ at $\stem$.

\smallskip
Now let $\tree_1$ be branching$_2$ at $\stem$ and assume $ \tilde\stem_{\ndt,f}<_\otimes (\ndu,g,\nds)$. Since $\stem$ is a proper stem, there exists  $\ndv >_1 \stem$ such that $ \tilde\stem_{\ndt,f}<_\otimes (\ndt,f,\ndv) \leqslant_\otimes (\ndu,g,\nds)$. Let $\ndw \in \tg{T_1}{\stem}$ be any node such that $\ndw \not\smile_1 \ndv$; such a node exists because $\tree_1$ is branching$_2$ at $\stem$. Then  $(\ndt,f,\ndw)>_\otimes \tilde\stem_{\ndt,f}$ and $(\ndt,f,\ndw) \not\smile_\otimes (\ndu,g,\nds)$.

Conversely, suppose that $\tree_1 \otimes \tree_2$ is branching$_2$ at $\tilde\stem_{\ndt,f}$. Fix $\ndv >_1 \stem$. Since $(\ndt,f,\ndv) >_\otimes \tilde\stem_{\ndt,f}$, there exists $(\ndu,g,\nds) >_\otimes \tilde\stem_{\ndt,f}$ with $(\ndu,g,\nds) \not\smile_\otimes (\ndt,f,\ndv)$. If $\ndu=\ndt$ and $g=f$, then $\nds >_1 \stem$ and $\nds \not\smile_1 \ndv$. Otherwise, the function $g$ is defined at $\ndt$ and $\stem \subseteq g(\ndt)$. Since $g(\ndt)$ is a path and $\stem$ is a proper stem, we may choose a node $(\ndt,f, \ndw)$ with $\ndw \in g(\ndt) \setminus \stem$. Then $\tilde\stem_{\ndt,f} <_\otimes (\ndt,f, \ndw) <_\otimes (\ndu,g,\nds)$. In particular $(\ndt,f,\ndw) \not\smile_\otimes (\ndt,f,\ndv)$ and the previous case can be applied.
\end{proof}


\section{Shuffles of trees}
\label{sec:Shuffles} 

Here we define the shuffle operation on trees, extending the
shuffles of linear orders from 
 \cite{Rosenstein} and  generalising sums of trees.

\begin{figure}[ht]
	\begin{center}
		\includegraphics[scale=0.6]{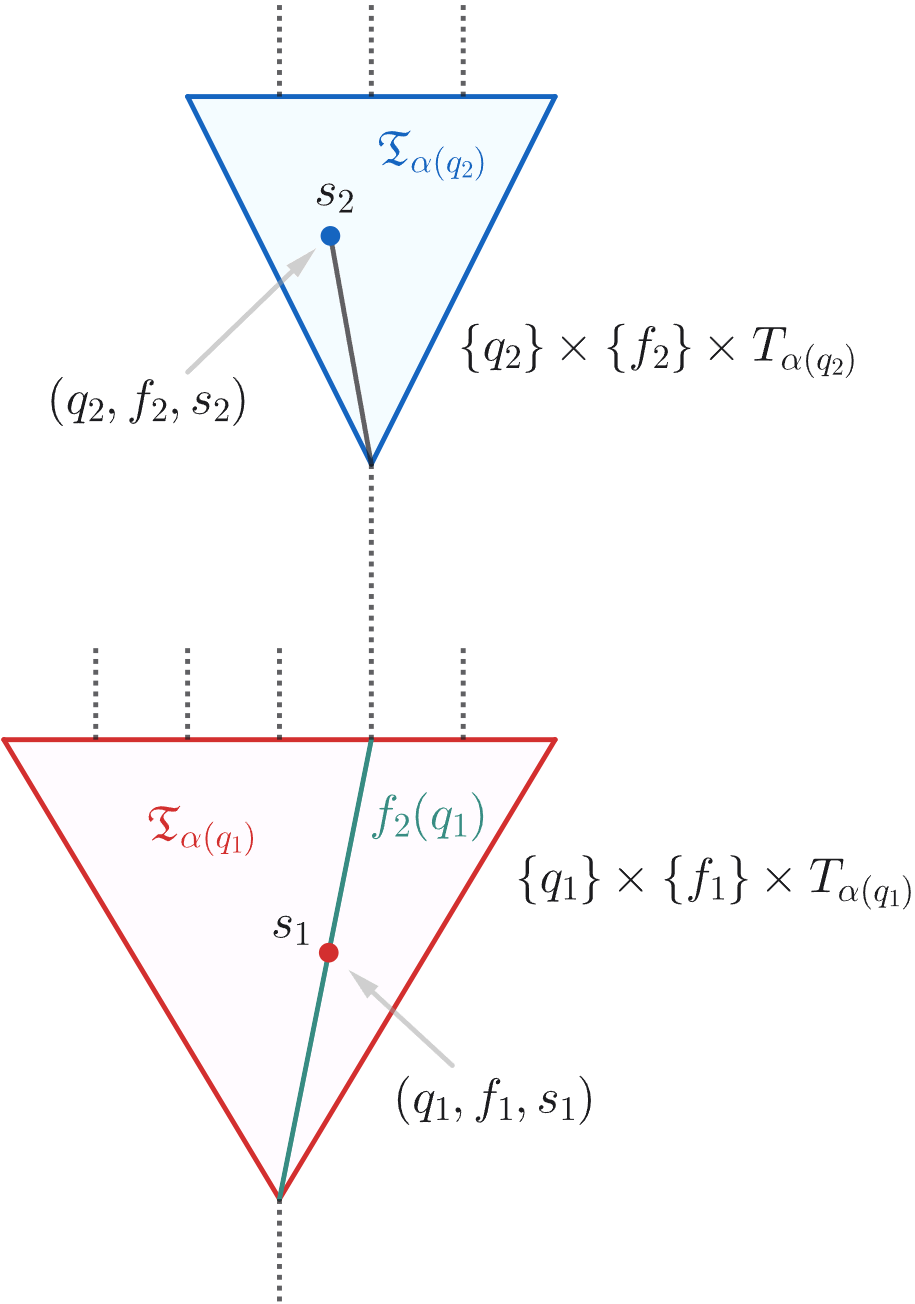}
	\end{center}
	\caption{The $\mathcal{Q}$-shuffle of a set of trees (see Definition \ref{def:shuffle}).\label{Fig:Shuffle}}
\end{figure}

Consider a non-zero ordinal  $n \leq \omega$ and let $\mathcal{Q} = \{Q_i \mid i < n\}$ be a partition of $\mathbb{Q}$ such that each $Q_i $ is dense in $\mathbb{Q}$.  Let $\alpha: \mathbb{Q} \to n$ be such that 
$\alpha(q) = i$ if and only if $q \in Q_i$ for each $q \in \mathbb{Q}$.  Consider a family of trees $\mathcal{F} = \{\tree_i\}_{i < n}$, where $\tree_{i} = (T_{i}; <_{i})$, and assume for convenience that the trees in $\mathcal{F}$ are pairwise disjoint. Write $\Paths(\mathcal{F})$ for $\bigcup_{i<n}\Paths(\tree_i)$. For each $q \in \mathbb{Q}$, set
\begin{equation}\label{eq:f_in_shuffle}
\begin{array}{l}
\mathrm{\Theta}_q(\mathcal{F}):=
\\  
\{f : \mathbb{Q}^{< q} \to \Paths(\mathcal{F}) \mid f(q') \in \Paths(\tree_{\alpha(q')}) \textrm{ for each } q' < q\}
\end{array}
\end{equation}
\begin{definition}\label{def:shuffle}
The $\mathcal{Q}$-shuffle of $\mathcal F$ is the structure   $\sigma_\mathcal{Q}(\mathcal F) :=  (\mathrm{\Omega}(\mathcal{F}); <_\sigma)$, where
\[
\mathrm{\Omega}(\mathcal{F}) := \{ (q,f,\nds) \mid q \in \mathbb{Q}, f \in \mathrm{\Theta}_q(\mathcal{F}), \textrm{ and } \nds \in T_{\alpha(q)} \}
\]
and the relation $<_\sigma$ is defined as follows: 
for  $(q_1,f_1,\nds_1), (q_2,f_2,\nds_2) \in \mathrm{\Omega}(\mathcal{F})$, $(q_1,f_1,\nds_1) <_\sigma (q_2,f_2,\nds_2)$ if and only if 

\smallskip
\noindent
(i) $q_1< q_2$ and  $f_2\rest_{\mathbb{Q}^{< q_1}} = f_1$ and $\nds_1 \in f_2(q_1)$, or \\   
(ii)  $q_1 =  q_2$, $f_1 =f_2$, and $s_1 <_{\alpha(q_1)} s_2$.  
\end{definition}
This construction is depicted in Figure \ref{Fig:Shuffle}.  It is clear from the definition that the first term in the triple $(q,f,\nds)$ is used to compare different rational coordinates, the second to compare path choices below $q$, and the third to compare nodes in $\tree_{\alpha(q)}$.

The following proposition is a straightforward consequence of Clause~(ii) in the previous definition.

\begin{proposition}\label{eq:isom_subtrees} For $q \in \mathbb{Q}$ and $f \in \mathrm{\Theta}_q(\mathcal{F})$, set 
\[
\tilde{T}_{q,f} := \{(q,f,\nds) \mid \nds \in T_{\alpha(q)}\} \quad \textrm{and} \quad \tilde{\tree}_{q,f} :=(\tilde{T}_{q,f} ; <_\sigma\,\rest_{\tilde{T}_{q,f}})
\]
Then the map $\varphi_{q,f} :  \tilde{T}_{q,f} \to T_{\alpha(q)}$ defined by $\varphi_{q,f}((q,f,\nds)) = \nds$, is an isomorphism between $\tilde{\tree}_{q,f}$ and $\tree_{\alpha(q)}$.
\end{proposition}

The shuffle of a family of trees can in fact be extended to a shuffle of a family of forests by simply considering the set $\mathcal{F}$ to contain arbitrary forests rather
than only trees.  This more general definition of the shuffle of a set of forests admits structures that cannot be obtained as the shuffle of trees only.  For example, consider a forest $\forestf$ that has infinitely many components, each of which is a tree in which each path is order-isomorphic to $(\mathbb Q;<)$, and each node $t \in F$ has exactly one sibling $s \in F$ in the sense that $\tl{F}{\ndt} = \tl{F}{\nds}$.  This forest $\forestf$ can be produced as the shuffle of a single forest $\forestg$ consisting of  two incomparable nodes.  However, $\forestf$ cannot be produced by any shuffle of a set of pairwise non-isomorphic finite trees.  In keeping with our earlier operations that were defined specifically on trees rather than forests, we will henceforth restrict our attention to shuffles of families of trees.

\begin{proposition}\label{prop:shuffles_of_trees}
For an ordinal $n \leq \omega$ 
and a family of trees 
$\mathcal{F} = \{\tree_i\}_{i < n}$, the following hold: 

\begin{enumerate}
\item For any two partitions  $\mathcal{Q}_1$ and  $\mathcal{Q}_2$ of $\mathbb{Q}$ into $n$ subsets that are dense in $\mathbb{Q}$, the shuffles $\sigma_{\mathcal{Q}_1}(\mathcal{F})$ and $\sigma_{\mathcal{Q}_2}(\mathcal{F})$ are order-isomorphic. 

\item Every shuffle is a forest.

\item The shuffle $\sigma_{\mathcal{Q}}(\mathcal{F})$ is a tree iff it is a linear order iff  all members of $\mathcal{F}$ are linear orders. 

\item If all trees in $\mathcal{F}$ are dense, then the shuffle $\sigma_{\mathcal{Q}}(\mathcal{F})$ is dense too.
\end{enumerate}

\end{proposition}

\begin{proof}
1. Assume
$\mathcal{Q}_1 = \{Q_{1,i} \mid i < n\}$ and  $\mathcal{Q}_2   = \{Q_{2,i} \mid i < n\}$. Then, we can use a back-and-forth technique to define an order-preserving bijection $\gamma$ from $\mathbb{Q}$ onto itself such that, for each $i$, $\gamma \rest_{Q_{1,i}}$ is an order preserving bijection from $Q_{1,i}$ onto $Q_{2,i}$.  It is then easy to construct an isomorphism between $\sigma_{\mathcal{Q}_1}(\mathcal{F})$ and $\sigma_{\mathcal{Q}_2}(\mathcal{F})$.

\smallskip\noindent
2. Observe that the definition of the set $\mathrm{\Theta}_q(\mathcal{F})$ in (\ref{eq:f_in_shuffle}) is similar to the definition of $\mathrm\Phi(\ndt)$ in Definition~\ref{def:tree-product}, with $q$ and $\mathbb Q$ playing the roles of $\ndt$ and $T_2$, respectively. Then we can easily adapt the proof of Proposition~\ref{prop: path-product is forest}.

\smallskip\noindent
3. It is immediately verified that, if every $\tree_i$ in $\mathcal{F}$ is a linear order, then $\sigma_{\mathcal{Q}}(\mathcal{F})$ is a linear order too, and hence a tree. Assume that, for some $i$, $\tree_i$ is not a linear order, so that it has at least two paths. Then, there exist $(q_1,f_1,s_1)$ and  $(q_2,f_2,s_2)$ in $\sigma_{\mathcal{Q}}(\mathcal{F})$ such that $\{ q \mid f_1(q) \not= f_2(q)  \}$ has no lower bound in $\mathbb{Q}$. This implies that no $(q,f,s)$ exists such that  $(q,f,s) <_{\sigma} (q_1,f_1,s_1)$ and $(q,f,s) <_{\sigma} (q_2,f_2,s_2)$.

\smallskip\noindent
4. Assume $(q_1,f_1,s_1) <_\sigma (q_2,f_2,s_2)$. If $q_1 = q_2$, then, by Definition~\ref{def:shuffle}, $f_1 = f_2$ and $\nds_1 <_{\alpha(q_1)} \nds_2$. The density of $\tree_{\alpha(q_1)}$ implies that there exists $\nds$ such that $(q_1,f_1,s_1) <_\sigma (q_1,f_1,s) <_\sigma(q_2,f_2,s_2)$. If instead $q_1 < q_2$ we can choose a $q$ in the open interval  $]q_1, q_2[$ and a node $\nds \in f_2(q)$.  This implies $(q_1,f_1,s_1) <_\sigma (q,f_2\rest_{\tl{\mathbb Q}{q}},s) <_\sigma(q_2,f_2,s_2)$.
\end{proof}

In light of Claim 1 in the above proposition, we may also speak of ``the'' shuffle $\sigma(\mathcal{F})$ without specifying a partition.

For $f \in \mathrm{\Theta}_q(\mathcal{F})$ and $f' \in \mathrm{\Theta}_{q'}(\mathcal{F})$ define $f \sim f'$ if and only if there exists $p \leqslant q,q'$ such that $f\rest_{\tl{\mathbb Q}{p}}= f'\rest_{\tl{\mathbb Q}{p}}$. The relation $\sim$ is an equivalence relation on $\bigcup_{q \in \mathbb{Q}}\mathrm{\Theta}_q(\mathcal{F})$. Write $[f]_\sim$ for the equivalence class of $f$ modulo $\sim$.
 Set
\[T_{[f]_\sim} := \{ (q,f',\nds) \in \mathrm{\Omega}(\mathcal{F}) \mid f' \sim f\}
\]
and $\tree_{[f]_\sim} := \left(T_{[f]_\sim};<_{\sigma}\,\rest_{T_{[f]_\sim}}\right)$.
Since $\sim$ is an equivalence relation, $T_{[f]_\sim}$ is well-defined.

\begin{proposition}\label{Prop: components of shuffles}
Every $\tree_{[f]_\sim}$ is a tree and these trees are exactly the
components of $\sigma(\mathcal{F})$.
\end{proposition}

\begin{proof}
Observe first that the nodes $(q,f,\nds)$ and $(q',f',\nds')$ in $\sigma_\mathcal{Q}(\mathcal F)$ have a common lower bound if and only if $f \sim f'$. The ``only if'' direction is trivial. Assume $f \sim f'$. The definition of the the relation $\sim$ implies that there exists a rational $r$  such that $f\rest_{\tleq{\mathbb Q}{r}}= f'\rest_{\tleq{\mathbb Q}{r}}$. Then, for any $\ndt \in f(r)$, the node $(r, f\rest_{\tl{\mathbb Q}{r}}, \ndt)$ is a common lower bound of $(q,f,\nds)$ and $(q',f',\nds')$. 
Hence, every $\tree_{[f]_\sim}$ is downward-connected. 
This implies that $\tree_{[f]_\sim}$ is a tree and that, if $f \not\sim f'$, then $T_{[f]_\sim}$ and $T_{[f']_\sim}$ are disjoint. 

Let   $\tree$ be a subtree of $\sigma(\mathcal{F})$ such that $T \supseteq T_{[f]_\sim}$ and let $(q,f', \nds)$ be any node in $\tree$. By the downward-connectedness in $\tree$ we have that $f' \sim f$ and hence $T= T_{[f]_\sim}$.  Since  every component of $\sigma(\mathcal{F})$ contains a tree of the form $\tree_{[f]_\sim}$, we have that every component has this form.\end{proof}

Write $\mathrm{\Phi}(\mathcal{F})$ for the set of all  $f^*: \mathbb{Q} \to \Paths(\mathcal{F})$
such that $f^*(q) \in \Paths(\tree_{\alpha(q)})$ for each $q \in  \mathbb{Q}$. 
For any $f^* \in \mathrm{\Phi}(\mathcal{F})$, we set 

\begin{equation}\label{eq:paths_f*}
\pathp_{f^*} := \{ (q,f,\nds) \mid f=f^*\!\!\restriction_{\mathbb{Q}^{< q}} \textrm{ and } \nds \in f^*(q) \}.
\end{equation}

\begin{proposition}\label{prop: paths in shuffle}
The set $\{ \pathp_{f^*} \mid f^* \in \mathrm{\Phi}(\mathcal{F}) \}$ is the set of all paths in $\sigma_{\mathcal{Q}}(\mathcal{F})$.
\end{proposition}

\begin{proof}
Assume $(q_1,f_1,s_1) \in \pathp_{f^*} $ and $(q_2,f_2,s_2) \in \pathp_{f^*} $, so that $f_1=f^*\rest_{\mathbb{Q}^{< q_1}}$ and $f_2=f^*\rest_{\mathbb{Q}^{< q_2}}$. Consider first the case $q_1 < q_2$. By the assumption on $f_1$ and $f_2$, we have $f_1=f_2\rest_{\mathbb{Q}^{< q_1}}$. Moreover, $f_2(q_1) = f^*(q_1)$ and hence $\nds_1 \in f_2(q_1)$. Thus, $(q_1,f_1,s_1) <_\sigma (q_2,f_2,s_2)$. If  $q_1 = q_2$ then $f_1=f_2$ and $\nds_1, \nds_2 \in f^*(q_1)$. Since $f^*(q_1)$ is a path in $\tree_{\alpha(q_1)}$, we have $(q_1,f_1,s_1) \leqslant_\sigma (q_2,f_2,s_2)$ or $(q_1,f_1,s_1) \geqslant_\sigma (q_2,f_2,s_2)$. Then $\pathp_{f^*} $ is linearly ordered.

Assume now $(q_1,f_1,s_1)  <_\sigma (q_2,f_2,s_2) \in \pathp_{f^*} $. If $q_1 < q_2$, 
then $f_1 = f_2\rest_{\mathbb{Q}^{<q_1}} = f^*\rest_{\mathbb{Q}^{< q_1}}$ and $\nds_1 \in f_2(q_1) = f^*(q_1)$, 
and hence  $(q_1,f_1,s_1)   \in \pathp_{f^*} $. If $q_1 = q_2$, then $\nds_1 <_{\alpha(q_1)} \nds_2$. Since $\nds_2 \in f^*(q_1)$, which is a path in $\tree_{\alpha(q_1)}$, it follows that $\nds_1 \in f^*(q_1)$. Therefore $(q_1,f_1,s_1)   \in \pathp_{f^*} $. This proves that  $\pathp_{f^*} $ is downward-closed, and hence any proper  linearly ordered  extension of this set must contain a node 
 $(q_,f,s)$ such that $(q_1,f_1,s_1)  <_\sigma (q_,f,s)  $ for all $(q_1,f_1,s_1)  \in \pathp_{f^*} $. Since $\mathbb Q$ is unbounded above, no such $(q_,f,s)$ exists.

\smallskip
Let $\tilde\pathp$ be a path in $\sigma(\mathcal{F})$. For all $(q_1,f_1,s_1), (q_2,f_2,s_2) \in \tilde\pathp$, either $f_1 \subseteq f_2$ or $f_2 \subseteq f_1$ and hence $f^* = \bigcup_{(q,f,s)\in \tilde\pathp}f$ is a function. Since $\tilde \pathp$ is downward closed,  $\dom{f^*}$ is downward closed in $\mathbb Q$, and the maximality of $\tilde \pathp$ implies $\dom{f^*}=\mathbb Q$.  Assume for contradiction that there exists a $q$ such that $q > r$ for all $r \in \dom{f^*}$. Consider a function $g \in \mathrm{\Theta}_q(\mathcal{F})$  extending $f^*$ and an element $\ndt$ of $T_{\alpha(q)}$. Then, we have $(q,g,\ndt) >_\sigma (r,f,\nds)$ for all $(r,f,\nds) \in \tilde\pathp$, which contradicts the maximality of $\tilde\pathp$.
To conclude that $\tilde\pathp = \pathp_{f^*}$, it remains only to observe that, given any $(q,f,\nds) \in \tilde\pathp$, $(q,f,\nds') \in \tilde\pathp$ for every $\nds' \in f^*(q)$. This follows from the fact that $\tilde\pathp$ contains elements of the form $(\ndr, f^*_{< \ndr}, \ndw)$, with $q < \ndr$, and is downward closed.
\end{proof}

The following notation for stems will be useful below. Given any stem $\stem$ in $\sigma(\mathcal{F})$:
\begin{description}[itemsep=0pt]
\item[(a)] $Q_\stem$ denotes the set of all $q$ such that $(q,f,\nds) \in \stem$ for some $f$ and $\nds$;
\item[(b)] $g_\stem$ denotes the union of all $f$ such that $(q,f,\nds) \in \stem$ for some $q$ and $\nds$;
\item[(c)] $\stem_q$, with $q \in Q_\stem$, denotes the set of all $\nds$ such that $(q,f,\nds) \in \stem$ for some $f$.
\end{description}
Note that, in the definition of  $\stem_q$, $f$ is unique. Indeed, if $(q,f,\nds) , (q,f',\nds')\in \stem$ for some $f' \not= f$, then Clause~(ii) in Definition~\ref{def:shuffle} implies $(q,f,\nds) \not\sim_\sigma(q,f',\nds')$, which contradicts  the linearity of $\stem$. Since $\stem$ is linearly ordered and downward closed, for any $q \in Q_\stem$, the set $\stem_q$, which is nonempty, is linearly ordered and downward closed in $\tree_{\alpha(q)}$ and hence it is a stem in this tree.

\smallskip
The  following classification of proper stems in a shuffle of trees will be used in Proposition~\ref{prop: branching in shuffle} below. Given any proper stem $\stem$ in $\sigma(\mathcal{F})$,

\begin{description}
\item[\bf 1.] $\stem$ is of Type $1$ if $Q_\stem$ has a maximum $q^*$ and $\stem_{q^*}$ is a proper stem in $\tree_{\alpha(q^*)}$;
\item[\bf 2.] $\stem$ is of Type $2$  if  $Q_\stem$ has a maximum $q^*$ and $\stem_{q^*}$ is a path in $\tree_{\alpha(q^*)}$;
\item[\bf 3.] $\stem$ is of Type $3$
if $Q_\stem$ has no maximum and $\mathbb{Q}\setminus Q_\stem$ has no minimum;
\item[\bf 4.] $\stem$ is of Type $4$  if $Q_\stem$ has no maximum and $\mathbb{Q}\setminus Q_\stem$ has a minimum $q_0$.
\end{description}
Observe first that, since $\stem$ is a stem, the set $Q_\stem$ is downward closed. Thus, the classification above is exhaustive, according to whether $Q_\stem$ has a maximum and whether $\mathbb Q\setminus Q_\stem$ has a minimum. Note that the particular case $Q_\stem = \mathbb Q$ is excluded because, in this case, $\stem$ would be a path rather than a proper stem.

In order to deal with stems of Type~4, we need the auxiliary notion of a tree (or forest) branching, or not branching, at $\emptyset$, which can be easily defined by replacing restricted quantifications in the definition of ``branching$_i$ at $\stem$'' with unrestricted ones. A forest $\forestf$ is branching$_1$ at $\emptyset$ if there are two paths $\pathp$ and $\pathq$ in $\forestf$ such that $\pathp \cap \pathq = \emptyset$, which implies that 
no tree is branching$_1$ at $\emptyset$, while every forest that is not a tree is branching$_1$ at $\emptyset$. Similarly, $\forestf$ is branching$_2$ at $\emptyset$ if, for every node $\ndt$ in $\forestf$, there exists a node $\ndu$ such that $\ndt \not\sim \ndu$. This condition is satisfied by some trees. Note that branching$_1$ still implies branching$_2$ when ``branching at $\emptyset$'' is considered.

If every $\tree_i$ in $\mathcal F$ is a linear order, then $\sigma_{\mathcal{Q}}(\mathcal{F})$ is trivially not branching at any stem in it. This limiting case is excluded in the following proposition.

\begin{proposition}\label{prop: branching in shuffle} Assume that, for some $j$, $\tree_j$ is not a linear order, and that $\stem$ is a proper stem in $\sigma(\mathcal{F})$.
Then:
\begin{description}[itemsep=0pt]
\item[(1)] for $\stem$ of Type $1$, the branching structure of $\sigma(\mathcal{F})$ at $\stem$ is the same as that of $\tree_{\alpha(q^*)}$ at  $\stem_{q^*}$;
\item[(2)] for $\stem$ of  Type $2$, $\sigma(\mathcal{F})$ is  branching$_1$, and hence   branching$_2$, at $\stem$;
\item[(3)] for $\stem$ of  Type $3$, $\sigma(\mathcal{F})$ is  branching$_1$, and hence  branching$_2$, at $\stem$;
\item[(4)] for $\stem$ of  Type $4$, the branching structure of $\sigma(\mathcal{F})$ at $\stem$ is the same as that of $\tree_{\alpha(q_0)}$ at  $\emptyset$.
\end{description}
\end{proposition}

\begin{proof} 
(1) Let $f$ be the element of $\mathrm{\Theta}_{q^*}(\mathcal{F})$ such that $(q^*,f,\nds) \in \stem$ for some, and hence for all, $\nds \in \stem_{q^*}$. Then, every path containing $\stem$ contains also  $\{(q^*,f,\nds) \mid \nds \in \stem_{q^*}\}$ and hence we can use  Proposition~\ref{eq:isom_subtrees} .

\smallskip\noindent
(2) In this case $\mathbb{Q} \setminus Q_\stem$ has no minimum.  Let $f^*_1$ and $f^*_2$ be functions from $\mathbb Q$ into $\Paths(\mathcal{F})$ such that: 
\\
(a) $f^*_1(q) = f^*_2(q) = g_\stem(q)$ for all $q < q^*$;
\\
(b)  $f^*_1(q^*) = f^*_2(q^*) = \stem_{q^*}$; 
\\
(c) for all $q > q^*$, $f^*_1(q),  f^*_2(q) \in \Paths(\tree_{\alpha(q)})$; and 
\\
(d)  $f^*_1(q) \not=  f^*_2(q)$ when $\tree_{\alpha(q)}$ is not a linear order.
\\ Consider the paths 
$\pathp_{f_1^*}$ and $\pathp_{f_2^*}$ as defined in (\ref{eq:paths_f*}). It is readily verified that $\stem \subset \pathp_{f_1^*}$ and $\stem \subset \pathp_{f_2^*}$, and that, by the density of each $Q_i$ in $\mathbb{Q}$, $\pathp_{f_1^*} \cap \pathp_{f_2^*}$ contains no node $(q,f,\nds) >_\sigma \stem $.

\smallskip\noindent
(3) This case can be dealt with in the same way as the previous one.

\smallskip\noindent
(4) We start with the property of branching$_1$ at $\stem$.    We will show that $\sigma(\mathcal{F})$ is not branching$_1$ at $\stem$.  Let $\pathp_{f_1^*}$ and $\pathp_{f_2^*}$ be two paths containing $\stem$, so that $f^*_1 \rest_{\mathbb{Q}^{<q_0}} = f^*_2 \rest_{\mathbb{Q}^{<q_0}} = g_\stem$.   Consider $f_1^*(q_0)$ and $f_2^*(q_0)$, which are paths in $\tree_{\alpha(q_0)}$ and hence there exists $\nds \in f_1^*(q_0)\cap f_2^*(q_0)$. Then $(q_0, g_\stem, \nds) \in \pathp_{f_1^*} \cap \pathp_{f_2^*}$,  hence $\pathp_{f_1^*}$ and $\pathp_{f_2^*}$ are undivided at $\stem$.

Assume now that $\sigma_{\mathcal{Q}}(\mathcal{F})$ is branching$_2$ at $\stem$ and consider any $\nds \in T_{\alpha(q_0)}$. We have to show that there exists $\ndu \in  T_{\alpha(q_0)}$ such that $\nds \not\smile \ndu$. Since $(q_0, g_\stem, \nds) >_\sigma \stem$, the branching$_2$ property of $\sigma_{\mathcal{Q}}(\mathcal{F})$ at $\stem$ implies that $(q_0, g_\stem, \nds)$ is not comparable with some $(q, f,\ndt) >_\sigma \stem$. If $q = q_0$, then $f=g_\stem$, $\ndt \in T_{\alpha(q_0)}$, and hence $\nds$ is not comparable with $\ndt$. Assume $q > q_0$ and consider $f(q_0)$. If $\nds \smile \ndu$ for every $\ndu \in f(q_0)$, then $\nds \in f(q_0)$ because this set, as a path in $\tree_{\alpha(q_0)}$, contains every node comparable with all of its elements. Hence, $(q_0, g_\stem, \nds) <_\sigma (q, f,\ndt)$, which contradicts a previous assumption.

Assume that $\tree_{\alpha(q_0)}$ is branching$_2$ at $\emptyset$, that is, for every $\ndt \in T_{\alpha(q_0)}$, there exists $\ndu \in T_{\alpha(q_0)}$ such that $\ndt \not\smile \ndu$. Consider any $(q, f, \nds) >_\sigma \stem$ and any $(q_0,g_\stem, \ndt) \leqslant_\sigma (q, f, \nds)$, which exists because $q_0 \leqslant q$ and $f\rest_{\mathbb{Q}^{<q_0}} = g_\stem$.  Let $\ndu$ be any node in  $T_{\alpha(q_0)}$ such that   $\ndt \not\smile \ndu$. Then $(q_0,g_\stem, \ndu)$ is not comparable with $(q, f, \nds)$.
\end{proof}

For any non-empty set $\mathcal{F}$ of trees, their shuffle $\sigma(\mathcal F)$ is not pathwise Dedekind complete, and therefore not Dedekind complete.  To see this, let $\pathp_{f^*}$ be a path in $\sigma(\mathcal F)$, and note that the set $X = \{ (q,f,s) \in \pathp_{f^*} \mid q > \sqrt{2}\}$ is bounded below but any proposed infimum would need $\sqrt{2}$ as rational first coordinate. 

\begin{lemma}\label{lem:unicity_q_f} Assume that $(q_1, f_1, \nds_1)$ and $(q_2, f_2, \nds_2)$ are distinct elements of a bridge $\patha$  in $\sigma_{\mathcal{Q}}(\mathcal{F})$ and that some  member of $\mathcal{F}$ is not a linear order. Then $q_1=q_2$ and $f_1 = f_2$.
\end{lemma}

\begin{proof} 
Assume $(q_1, f_1, \nds_1) <_\sigma (q_2, f_2, \nds_2)$ and, for contradiction, $q_1 < q_2$. By the density of the $Q_i$'s in $\mathbb Q$, we can consider a $q$ such that $q_1 < q < q_2$ and the tree $\tree_{\alpha(q)}$ is not a linear order. Let $f$ be $f_2\rest_{\tl{\mathbb Q}{q}}$. Then, for every $\nds \in f_2(q)$, $(q_1, f_1, \nds_1) <_\sigma (q, f, \nds) <_\sigma (q_2, f_2, \nds_2)$, and hence $(q, f, \nds) \in \patha$. Consider any path $\pathp_{f^*}$, as defined in (\ref{eq:paths_f*}), such that $f^*\rest_{\tl{\mathbb Q}{q}} = f$ and $f^*(q) \neq f_2(q)$. This implies that, for $\nds' \in f_2(q) \setminus f^*(q)$, $(q, f, \nds') \in \patha \setminus\pathp_{f^*}$. Then, $\pathp_{f^*} \cap \patha \neq \emptyset$ and  $\patha \not\subseteq \pathp_{f^*}$, which contradicts the assumption that $\patha$ is a bridge.\end{proof}

The previous lemma implies that every bridge in $\sigma_{\mathcal{Q}}(\mathcal{F})$ is a bridge in some $\tilde{\tree}_{q,f}$ defined in Proposition~\ref{eq:isom_subtrees}, where 
we have also stated that every $\tilde{\tree}_{q,f}$ is isomorphic to $\tree_{\alpha(q)}$ via the function $\varphi_{q,f}$.  Then, we can conclude that every maximal bridge in $\sigma_{\mathcal{Q}}(\mathcal{F})$ is of the form $\varphi^{-1}_{q,f}(\patha)$, for some $q$ and $f$, where $\patha$ is a maximal bridge in $\tree_{\alpha(q)}$. This yields the following proposition. 

\begin{proposition}\label{prop:condensation_of_shuffles} Assume that at least a tree in $\mathcal{F}$ is not a linear order.
Then condensation of the shuffle $\sigma_{\mathcal{Q}}(\mathcal{F})$ is isomorphic to the shuffle $\sigma_{\mathcal{Q}}(\bridge{\mathcal{F}})$, where $\bridge{\mathcal{F}}$ is the set of condensations of all trees in $\mathcal{F}$.
\end{proposition}

\begin{proof}
Consider a function $\psi$ mapping an arbitrary element $(q,f,\nds)$ of $\sigma_{\mathcal{Q}}(\mathcal{F})$ to $(q,\bridge{f},\bridge{\nds})$, where $\bridge{\nds}$ is the maximal bridge containing $\nds$ in $\tree_{\alpha(q)}$ and, for a rational $\ndr\in\dom f$, $\bridge{f}(r)$ is the condensation of the path $f(r)$ in $\tree_{\alpha(r)}$. By Proposition~4.11 in \cite{GorankoKellermanZanardo2022a}, $\bridge{f}(r)$ is a path in $\bridge{\tree_{\alpha(r)}}$. Then $\psi$ is well defined as a function from $\sigma_{\mathcal{Q}}(\mathcal{F})$ into $\bridge{\sigma_{\mathcal{Q}}(\mathcal{F})}$. Now the conclusion follows from the above observations about the form of maximal bridges in $\sigma_{\mathcal{Q}}(\mathcal{F})$, by an argument similar to that used in the proof of Proposition~\ref{prop:condensation_of_path_products}.
\end{proof}

\vcut{
<<<<<<<<4 \section{Some applications}
\label{sec:applications} 

Suggested applications:  
\begin{itemize}
\item Transfer of properties from addends, factors, etc.  to sums, products, etc., using Feferman-Vaught compositional approach. In particular: composing strategies in EF-games. 

\item What else? 

\vnote{Possible application: to layered temporal models, with several layers of time granularity.} 
\end{itemize}
}

\section{Concluding remarks}
\label{sec:concluding} 

In this paper we have continued the development and investigation of the general structural theory of trees initiated in \cite{GorankoKellermanZanardo2022a} and \cite{GorankoKellermanZanardo2022b}, by introducing and studying basic natural operations on families of trees, including sums, products, and shuffles.  Various directions for further study emerge or remain open.  Here we briefly mention some avenues for future work.

Having defined basic operations on trees, it is natural to further develop their structural theory by exploring classes of trees generated from an initial set of very small and simple trees and closing this set under the application of some of the operations developed in this paper.  In doing so, one obtains definitions of these classes of trees that are inductive and constructive, which allows for the further study of their mathematical and logical properties.

This approach has been used with great effect for several classes of linear orders, yielding for example Hausdorff's characterisation of scattered linear orders (\cite{Hausdorff}) and the theorem of La\"{u}chli and Leonard (\cite{LauchliLeonard}) also for the class of scattered linear orders.  Other classes of linear orders that have been studied in this manner include the class of $\aleph_0$-categorical linear orders (\cite{RosensteinPaper}), linear orders that have only finitely many $1$-types (\cite{RubinClass}), the class of complete linear orders (\cite{GurevichClass}), the class of continuous linear orders (\cite{DoetsPaper}), and the class of all linear orders (\cite{LauchliLeonard}).  In future work we intend to obtain results of these kinds for specific classes of trees.

We also envisage that the operations developed here can be used to explore the logical theories of important classes of trees, for example to obtain new results in the spirit of the first-order composition and preservation results of Feferman and Vaught (\cite{feferman1959first}), to devise winning strategies in Ehrenfeucht-Fra{\"i}ss{\'e} games on trees (\cite{Ebbinghaus2005FMT}), and to characterise the first-order definability and undefinability of properties of trees and classes of trees.

\bigskip\bigskip

\noindent \textbf{AI declaration}

\bigskip

\noindent The artificial intelligence models ChatGPT and Claude were used to proofread the manuscript, including checking the arguments, which helped the authors identify and correct a number of errors and unclear passages.  They were also used for language editing and for formatting the LaTeX source.  All mathematical content, and all corrections made, are the authors' own, and the authors take full responsibility for the paper.

\bigskip




\bibliographystyle{amsplain} 
\bibliography{trees}

@phdthesis{KellermanThesis,
    author = "R. Kellerman",
    title = "Logical Theories of Trees",
    school = "University of the Witwatersrand, Johannesburg",
    year = "2010",
    url = {http://wiredspace.wits.ac.za/handle/10539/9150}, 
     }

@article{GorankoKellermanZanardo2022a,
    author = "V. Goranko and R. Kellerman and A. Zanardo",
    title = "{Structural theory of trees. {I.} Branching and condensations of trees}",
    journal = {Contributions to Discrete Mathematics}, 
  volume = "18",
  number = "2",  
    year = "2023",
    pages = "188--209", 
     }

@article{GorankoKellermanZanardo2022b,
    author = "R. Kellerman and A. Zanardo and V. Goranko",
    title = "{Structural theory of trees. {II.} Completeness and completions of trees}",
    journal = {Contributions to Discrete Mathematics}, 
  volume = "18",
  number = "2",  
    year = "2023",
    pages = "210--233"
     }

@article{Kellerman2018,
    author = "R. Kellerman",
    title = "First-order theories of bounded trees",
    journal = "Archive for Mathematical Logic",
    volume = "61",
    year = "2022",
    pages = "263--297"
    }

@article{DoetsPaper,
	author = "Doets, K.",
	title = "Monadic {$\Pi_1^1$}-Theories of {$\Pi_1^1$}-Properties",
	journal = "Notre Dame Journal of Formal Logic",
	volume = "30",
	pages = "224--240", 
	year = "1989"}

@article{GurevichClass,
	author = "Y. Gurevich",
	title = "Expanded theory of ordered Abelian groups",
	journal = "Annals of Mathematical Logic",
	volume = "12",
	pages = "193--228", 
	year = "1977"}

@article{Hausdorff,
	author = "F. Hausdorff",
	title = "Grundz{\"{u}}ge einer Teorie der Geordnete Mengen",
	journal = "Mathematische Annalen",
	volume = "65",
	pages = "435--505",
	year = "1908"}

@article{Jech,
    author = "T. Jech",
    title = "Trees",
    journal = "Journal of Symbolic Logic",
    volume = "36",
    year = "1971",
    pages = "1--14"    }

@article{LauchliLeonard,
	author = "H. L{\"{a}}uchli and J. Leonard",
	title = "On the elementary theory of linear order",
	journal = "Fundamenta mathematicae",
	volume = "59",
	pages = "109--116", 
	year = "1966"}

@article{RosensteinPaper,
	author = "J. Rosenstein",
	title = "$\aleph_0$-categoricity of linear orderings",
	journal = "Fundamenta mathematicae",
	volume = "64",
	pages = "1--5", 
	year = "1969"}

@article{RubinClass,
	author = "M. Rubin",
	title = "Theories of linear order",
	journal = "Israel Journal of Mathematics",
	volume = "17",
	pages = "392--443", 
	year = "1974"}

@incollection{Todorcevic,
    author = "S. Todor\v{c}evi\'{c}",
    title = "Trees and Linearly Ordered Sets",
    booktitle = "Handbook of Set Theoretic Topology",
    editor = "K. Kunen and J.E. Vaughan",
    publisher = "North-Holland",
    year = "1984",
    pages = "235--293",
}

@book{Rosenstein,
    author = "Rosenstein, J.G.",
    title = "Linear Orderings",
    publisher = "Academic Press",
    address = "New York",
    year = "1982"}

@article{feferman1959first,
  author    = {Feferman, Solomon and Vaught, Robert L.},
  title     = {The first-order properties of products of algebraic systems},
  journal   = {Fundamenta Mathematicae},
  volume    = {47},
  number    = {1},
  pages     = {57--103},
  year      = {1959},
  publisher = {Institute of Mathematics Polish Academy of Sciences},
  url       = {https://icm.edu.pl}
}

@book{Ebbinghaus2005FMT,
  title     = {Finite Model Theory},
  author    = {Ebbinghaus, Heinz-Dieter and Flum, Jörg},
  year      = {2005},
  edition   = {2},
  publisher = {Springer},
  address   = {Berlin, Heidelberg},
  isbn      = {978-3-540-28787-2},
  doi       = {10.1007/b138670}
}



\end{document}